\documentclass[11pt]{amsart}
\usepackage{amsfonts,amssymb,amsthm}
\usepackage{amsmath,amscd}
\IfFileExists{pstricks.sty}{\usepackage{pstricks}}{}
\IfFileExists{pst-node.sty}{\usepackage{pstricks,pst-node}}{}
\usepackage{mathrsfs}
\usepackage[all]{xy}
\usepackage{xcolor}
\makeatletter
\newcommand{\chg@strike}[1]{\leavevmode\begingroup
  \setbox\z@=\hbox{#1}\dimen@=.5\ht\z@\advance\dimen@ by -.5\dp\z@
  \rlap{\copy\z@}\raise\dimen@\hbox{\color{red}\rule{\wd\z@}{.45pt}}\endgroup}
\newcommand{\chg@math}[2]{\chg@strike{$\m@th#1#2$}}
\makeatother

\DeclareMathAlphabet{\mathpzc}{OT1}{pzc}{m}{it}

\theoremstyle{plain}
\newtheorem{Thm}{Theorem}[section]
\newtheorem{Prop}[Thm]{Proposition}
\newtheorem{Lem}[Thm]{Lemma}

\theoremstyle{definition}

\numberwithin{equation}{section}

\newcommand{\q}{v}
\newcommand{\dphr}{\dot\phi_{r}}
\newcommand{\phr}{\phi_{r}}
\newcommand{\dphrz}{\dot\phi_{r,\mbz}}
\newcommand{\phrz}{\phi_{r,\mbz}}
\newcommand{\phrk}{\phi_{r,\mpK}}
\newcommand{\dphrk}{\dot\phi_{r,\mpK}}

\newcommand{\dPhrz}{\dot\Phi_{r,\sZ}}
\newcommand{\Phrz}{\Phi_{r,\sZ}}
\newcommand{\Phrk}{\Phi_{r,\mpK}}
\newcommand{\dPhrk}{\dot\Phi_{r,\mpK}}

\newcommand{\mpK}{\mathscr R}
\newcommand{\qn}{\mathfrak{q}(n)}
\newcommand{\U}{{\mathcal U(\qn)}}
\newcommand{\Un}{{\mathcal U(\qn)}}
\newcommand{\Unz}{{\mathcal U(\qn)_\mbz}}

\newcommand{\Unk}{{\mathcal U(\qn)_{\mpK}}}
\newcommand{\UnFp}{\mathcal U(\qn)_{\mathbb F_p}}
\newcommand{\Fp}{\mathbb F_p}
\newcommand{\Unkp}{{\mathcal U(\qn)^+_\mpK}}

\newcommand{\Unkm}{{\mathcal U(\qn)^-_\mpK}}
\newcommand{\Unkz}{{\mathcal U(\qn)^0_\mpK}}

\newcommand{\tUnkp}{{\mathcal U}(\qn)^{+,0}_{\mpK}}
\newcommand{\tUn}{{\mathcal U}(\qn)}
\newcommand{\Unknu}{{{\mathcal U}(\qn)_{\mpK,\nu}}}
\newcommand{\tUnkm}{{\mathcal U}(\qn)^{-,0}_{\mpK}}

\newcommand{\tUnkpq}{{U}_\vep(\qn)^{+,0}_{\mpK}}
\newcommand{\tUnq}{{U}_\vep(\qn)}
\newcommand{\Unknuq}{U_\vep(\qn)_{\mpK,\nu}}
\newcommand{\tUnkmq}{U_\vep(\qn)^{-,0}_{\mpK}}

\newcommand{\dUn}{{\dot {\mathcal U}(\qn)}}
\newcommand{\dUnz}{{\dot {\mathcal U}(\qn)_\mbz}}
\newcommand{\dUnk}{{\dot {\mathcal U}(\qn)_{\mpK}}}

\newcommand{\Ser}{\frak H_r^c}
\newcommand{\Serz}{\frak H_{r,\mbz}^c}
\newcommand{\Qr}{{\mathcal Q}(n,r)}
\newcommand{\Qrz}{{\mathcal Q}(n,r)_\mbz}
\newcommand{\Qrk}{{\mathcal Q}(n,r)_{\mpK}}
\newcommand{\QrFp}{{\mathcal Q}(n,r)_{\mathbb F_p}}
\newcommand{\QprFp}{{\mathcal Q}(n,pr)_{\mathbb F_p}}
\newcommand{\Knr}{\mathcal{U}(n,r)_\mbz}

\newcommand{\dUnq}{{\dot U_v(\qn)}}
\newcommand{\Uq}{U_v(\qn)}
\newcommand{\Unq}{U_v(\qn)}
\newcommand{\Unkq}{U_{\ep}(\qn)_{\mpK}}

\newcommand{\Unkpq}{U_{\ep}(\qn)_{\mpK}^+}
\newcommand{\Unkmq}{U_{\ep}(\qn)_{\mpK}^-}
\newcommand{\Unkzq}{U_{\ep}(\qn)_{\mpK}^0}
\newcommand{\Unzq}{U_v(\qn)_\sZ}

\newcommand{\Qrq}{{\mathcal Q}_v(n,r)}
\newcommand{\Qrzq}{{\mathcal Q}_v(n,r)_\sZ}
\newcommand{\Qrkq}{{\mathcal Q}_{\ep}(n,r)_\mpK}
\newcommand{\Qlrkq}{{\mathcal Q}_{\ep}(n,lr)_\mpK}
\newcommand{\Unzqe}{{U_v(\qn_0)_\sZ}}
\newcommand{\dUnzq}{{\dot U_v(\qn)_\sZ}}
\newcommand{\dUnkq}{{\dot U_\ep(\qn)_\mpK}}

\newcommand{\HC}{\mathcal H^c_r}

\newcommand{\Knrq}{{U}_v(n,r)_\sZ}
\newcommand{\Mn}{M_n(\mbn|\mbz_2)}
\newcommand{\Mnr}{M_n(\mbn|\mbz_2)_r}
\newcommand{\Lanr}{\Lambda(n,r)}

\newcommand{\Vn}{{\mathcal Q}(n)_\mpK}

\newcommand{\Vnp}{{\mathcal Q}(n)_\mpK^+}

\newcommand{\Vnz}{{\mathcal Q}(n)_\mpK^0}

\newcommand{\Vnm}{{\mathcal Q}(n)_\mpK^-}

\newcommand{\msQ}{\mathscr Q}

\newcommand{\han}{\subseteq}

\newcommand{\bse}{\boldsymbol{e}}

\newcommand{\Kla}{\left[{K\atop\la}\right]}

\def\bpa#1#2{\left({#1\atop #2}\right)}
\def\pa#1#2{\big({#1\atop #2}\big)}

\def\gp#1#2{\left[{#1\atop #2}\right]}
\def\sgp#1#2{\big[{#1\atop #2}\big]}
\def\sgpv#1#2{\big[{#1\atop #2}\big]_{\vep}}
\def\gpv#1#2{\left[{#1\atop #2}\right]_{\vep}}
\def\ggp#1#2{\left[\kern-3.2pt\left[{#1\atop #2}\right]\kern-3.2pt\right]}

\def\fS{{\frak S}}

\def\sfF{{\mathsf F}}

\def\sC{{\mathcal C}}

\def\sH{{\mathcal H}}

\def\sZ{{\mathcal Z}}

\def\deg{{\rm deg}}

\newcommand{\mbzn}{\mathbb Z^{n}}
\newcommand{\mbnn}{\mathbb N^{n}}

\newcommand{\bfdim}{{\mathbf{dim\,}}}

\newcommand{\ttu}{\mathfrak{u}}

\newcommand{\ttm}{{\frak m}}

\def\leq{\leqslant}\def\geq{\geqslant}
\def\le{\leqslant}

\newcommand{\dt}{\delta}

\newcommand{\vi}{\eta}
\newcommand{\bvi}{\boldsymbol{\eta}}

 \newcommand{\ep}{\varepsilon}
  \newcommand{\vep}{\varepsilon}
 \newcommand{\al}{\alpha}
 \newcommand{\bt}{\beta}
 
 \newcommand{\ti}{\widetilde}

\newcommand{\sg}{\sigma}

\newcommand{\ot}{\otimes}

\newcommand{\ol}{\overline}

\newcommand{\ra}{\rightarrow}
 \newcommand{\la}{{\lambda}}

 \newcommand{\La}{\Lambda}

 \newcommand{\eap}{{e}^{(A^+)}}
 \newcommand{\ecp}{{e}^{(C^+)}}
  \newcommand{\Eap}{E^{(A^+)}}
  \newcommand{\Ecp}{E^{(C^+)}}

 \newcommand{\faf}{{f}^{(A^-)}}
 \newcommand{\fcf}{{f}^{(C^-)}}
 \newcommand{\Faf}{F^{(A^-)}}
 \newcommand{\Fcf}{F^{(C^-)}}

 \newcommand{\mbn}{\mathbb N}
 \newcommand{\mbq}{\mathbb Q}
 \newcommand{\mbc}{\mathbb C}
 \newcommand{\mbz}{\mathbb Z}

 \newcommand{\bfj}{{\mathbf{j}}}

\newcommand{\bfv}{{\vep}}

\newcommand{\End}{\operatorname{End}}

\newcommand{\spann}{\operatorname{span}}

\def\ro{\text{\rm ro}}
\def\co{\text{\rm co}}

\newcommand{\bfsg}{{\boldsymbol\sigma}}

\def\bfdim{{\text{\bf dim}}}

\begin{document}
\title{Presenting integral queer Schur superalgebras}

\author{Qiang Fu}
\address{School of Mathematical Sciences,
Key Laboratory of Intelligent Computing and Applications (Ministry of Education),
Tongji University, Shanghai, 200092, China.}
\email{q.fu@hotmail.com, q.fu@tongji.edu.cn}

\author{Chengquan Sun}
\address{School of Mathematics and Statistics, Ningbo University, Ningbo, 315211, China.}
\email{sunchengquan@nbu.edu.cn}
\thanks{Supported by the National Natural Science Foundation
of China (12371032, 12431002)}

\begin{abstract}
Queer Schur superalgebras  \( \Qr\)  are foundational objects in super-representation theory, providing a crucial bridge between the representation theories of queer Lie superalgebras \(\qn\) and Sergeev superalgebras.
Let $\Un$ denote the universal  enveloping algebra of the queer Lie superalgebra $\qn$.   There exists a canonical  surjective superalgebra homomorphism $\phr:\Un\ra\Qr$.
Set $\Qrz=\phr(\Unz)$, where
 $\Unz$ is the integral form of  $\Un$.
For a commutative ring $\mpK$, define $\Qrk=\Qrz\ot_\mbz\mpK$.
In this paper, we establish a presentation of $\Qrk$
by explicit generators and relations over an arbitrary commutative ring $\mpK$.
We further extend this result to the quantum setting, obtaining an analogous presentation for the quantum queer Schur superalgebra over any parameter ring.
As a key application,  we employ these presentations to construct Frobenius morphisms for both the classical and quantum queer Schur superalgebras.
These morphisms  furnish the necessary framework for exploring characteristic-dependent phenomena in super-representation theory.

\end{abstract}
 \sloppy \maketitle

\section{Introduction}
Schur-Weyl duality is a fundamental result in representation theory, establishing a bridge between the  irreducible representations of the symmetric group $\fS_r$ and the polynomial representations of the general linear group $GL_n(\mbc)$. The key ingredient of this duality is a class of important finite dimensional endomorphism algebras, the Schur algebras.
In 1985, Drinfeld and Jimbo  \cite{Drinfeld,Ji85}
introduced quantum deformations of enveloping algebras for semisimple Lie algebras, parameterized by $\q$.
These fundamental structures, now known as Drinfeld--Jimbo quantum groups, generalize classical Lie theoretic objects to the quantum setting. The Hecke algebra $\sH_r$ of the symmetric group similarly provides a $\q$-deformation of the group algebra $\mbq\fS_r$.
The $\q$-deformation of Schur algebras is referred to as quantum Schur algebras (see Dipper--James \cite{DJ89,DJ91}).
Jimbo \cite{Ji} established the quantum Schur--Weyl duality, which connects the quantum $\frak{gl}_n$ with the Hecke algebra $\sH_r$.

Let $\qn$ denote the queer Lie superalgebra equipped with its natural representation $V$.
The natural action of  $\qn$ on the \(r\)-fold tensor power $V^{\ot r}$ induces a superalgebra homomorphism  $\phr:\Un\ra\End_\mbq (V^{\otimes r})$, where
$\Un$ is the universal enveloping algebra of $\qn$ over $\mbq$.
The image of this homomorphism, $\Qr=\phr (\Un)$, is known as the queer Schur superalgebra.
Sergeev \cite{Ser85}  constructed a representation of the Sergeev superalgebra  $\Ser$ on $V^{\otimes r}$, and proved  that  $\Qr=\End_{\Ser}(V^{\otimes r}).$
Olshanski \cite{Olshanski} later extended this duality to the quantum setting, formulating a quantum version of Sergeev duality.

In \cite{DG}, Doty and Giaquinto gave a presentation of Schur algebras and quantum Schur algebras by generators and relations.
These results were subsequently extended to generalized Schur algebras in \cite{Doty03,DGS1,DGS2} and to the super case in \cite{EK}. In \cite{DW15} Du and Wan obtained a presentation of the queer Schur superalgebra $\Qr$ over $\mbq$ along with its quantum analogue.
In the present paper,  we establish a presentation of the queer Schur superalgebra $\Qrk$ over an arbitrary  commutative ring $\mpK$ as well as its quantum analogue.

Originating in Galois theory, Frobenius morphisms play a fundamental role in algebraic group theory, where Frobenius kernels are essential for studying rational representations of algebraic groups.
Lusztig \cite{Lu90,Lu90a}  constructed a quantum Frobenius morphism for quantum groups at an $l$-root of unity, yielding  an integral lift of the Frobenius morphism on universal enveloping algebras in positive characteristic. The quantum Frobenius morphism was subsequently shown in \cite{Mc} to descend to maps between quantum Schur algebras. As an application of our presentations, we construct Frobenius morphisms for both the queer Schur superalgebra and its quantum analogue.

The paper is organized as follows.  In \S2, we recall the definition of the queer Lie superalgebra
 $\qn$ and the queer Schur superalgebra $\Qr$. In \S3 we
establish presentations for both the superalgebra $\Unk$ and its modified version $\dUnk$ over an arbitrary commutative ring $\mpK$.
The presentations of the queer  Schur superalgebra $\Qrk$ over any commutative ring $\mpK$ are given in Theorem \ref{ker of phrk} and \ref{ker of dphrk}. Using these results we then construct  the Frobenius morphism  between queer Schur superalgebras in Theorem \ref{Frobenius morphism for queer Schur algebras}.
In \S5 we recall the definition of the quantum  superalgebra $\Unq$
and the quantum queer Schur superalgebra $\Qrq$ over $\mbq(\q)$, where  $v$ is an indeterminate. Let $\mpK$ be a commutative ring containing an invertible element $\ep$. In \S6 we provide presentations of the quantum superalgebra $\Unkq$ and the modified quantum superalgebra $\dUnkq$ over $\mpK$.
Theorem \ref{ker of Phrk} gives a presentation of the quantum queer Schur superalgebra $\Qrkq$ over $\mpK$ by generators and relations, which is compatible with the presentation of $\Unkq$.
Furthermore, Theorem \ref{ker of dPhrk} establishes a second presentation of $\Qrkq$, compatible with that of $\dUnkq$.
Using these results   we construct the quantum Frobenius  morphism
$\ti\sfF_r:\Qlrkq\ra\Qrk$ in Theorem \ref{Frobenius morphism for quantum queer Schur algebras}.
Entirely analogous results hold for the quantum Schur superalgebra.


\section{The queer Lie superalgebra
 $\qn$ and the queer Schur superalgebra $\Qr$}

\subsection{ Definition of
 $\qn$ and its universal enveloping algebra }
Let $\frak {gl}(n|n)$ be the general linear Lie superalgebra over $\mbq$ consisting of matrices of the form
$
 \bigg(\begin{array}{ll}
A & B \\
C & D
\end{array}\bigg),
$
where $A, B, C, D$ are $n\times n$ matrices. Let $I(n|n)=\{1,2,\ldots, n,-1,-2,\ldots, -n\}$. We label the rows and columns of the above matrix by $I(n|n)$.
The queer Lie superalgebra $\qn$ is the subalgebra of $\frak {gl}(n|n)$ consisting of matrices of the form
$
\left(\begin{array}{ll}
A & B \\
B & A
\end{array}\right),
$
where $A$ and $B$ are arbitrary $n\times n$ matrices.

For $i,j \in I(n|n)$, let $E_{i,j}\in \frak {gl}(n|n)$ be the matrix  $(a_{k,l})$ with $a_{k,l}=\dt_{i,k}\dt_{j,l}$.
For $1\leq i\neq j\leq n$, we set
\begin{equation*}\label{basis of qn}
\begin{split}
   h_i & =E_{i,i}+E_{-i,-i},\quad h_{\bar i}=E_{i,-i}+E_{-i,i}, \\
   x_{i,j}  & =E_{i,j}+E_{-i,-j},\quad \bar x_{i,j}=E_{i,-j}+E_{-i,j}.
\end{split}
\end{equation*}
Furthermore for $1\leq i\leq n-1$, let
\begin{equation*}
  \begin{split}
   e_i & = x_{i,i+1} = E_{i,i+1}+E_{-i,-i-1},\quad e_{\bar i}=\bar x_{i,i+1}= E_{i,-i-1}+E_{-i,i+1},\\
   f_i & = x_{i+1,i} = E_{i+1,i}+E_{-i-1,-i},\quad f_{\bar i}=\bar x_{i+1,i}= E_{i+1,-i}+E_{-i-1,i}.
\end{split}
\end{equation*}
The set $\{h_i,h_{\bar i},x_{i,j},\bar x_{i,j}|1\leq i\neq j\leq n\}$ forms a homogeneous basis for $\qn$.

Let $\mbz_2=\{0,1\}$.
Given a $\mbz_2$-graded vector space $V$ decomposed as  $V=V_{ 0}+V_{  1}$,
we write $\hat v\in\mbz_2$ for the degree of a homogeneous element $v\in V$.
If $A$ is an
associative superalgebra and $x,y\in A$ are homogeneous elements, then we write $[x,y]=xy-(-1)^{\hat x\hat y}yx$.

Let $\Un$ be the universal enveloping superalgebra of $\qn$ over $\mbq$. It is known that $\qn$ can naturally be viewed as a subspace of the universal enveloping algebra $\Un$.
The following result was given in \cite[Prop. 1.1]{GJKK} and \cite{LS}.

\begin{Prop}\label{Un}
  The universal enveloping superalgebra $\Un$ is the associative superalgebra generated by even generators $h_i, e_j, f_j,$ and odd generators $h_{\bar{i}}, e_{\bar{j}}, f_{\bar{j}},$ with $1\leq i\leq n$ and $1\leq j\leq n-1$ subject to the following relations:
  \begin{equation*}
 \mathrm{(QS1)}
\begin{split}
[h_i, h_j]&=0,\ [h_i, h_{\bar{j}} ]=0,\ [h_{\bar{i}},\ h_{\bar{j}} ]=\delta_{ij}2h_i;
\end{split}
\end{equation*}
  \begin{equation*}
 \mathrm{(QS2)}   \begin{split}
      & [h_i, e_j]=(\delta_{i,j}-\delta_{i,j+1})e_j,\ [h_i, e_{\bar{j}} ]=(\delta_{i,j}-\delta_{i,j+1})e_{\bar{j}}, \\
       & [h_i, f_j ]=-(\delta_{i,j}-\delta_{i,j+1})f_j,\ [h_i, f_{\bar{j}} ]=-(\delta_{i,j}-\delta_{i,j+1}) f_{\bar{j}};
  \end{split}
  \end{equation*}
  \begin{equation*}
 \mathrm{(QS3)}   \begin{split}
      & [h_{\bar{i}}, e_j]=(\delta_{i,j}-\delta_{i,j+1})e_{\bar{j}},\  [h_{\bar{i}}, f_j]=-(\delta_{i,j}-\delta_{i,j+1})f_{\bar{j}}, \\
       & [h_{\bar{i}},\ e_{\bar{j}} ]=
       \begin{cases}
       e_j, & \mathrm{\ if\ } i=j\mathrm{\ or\ }j+1, \\
       0, & \mathrm{otherwise},
       \end{cases}
       [h_{\bar{i}}, f_{\bar{j}} ]=\begin{cases}
                                       f_j, & \mathrm{if\ } i=j\mathrm{\ or\ }j+1, \\
                                       0, & \mathrm{otherwise};
                                     \end{cases}
  \end{split}
  \end{equation*}
  \begin{equation*}
 \mathrm{(QS4)}   \begin{split}
      & [e_i, f_j]=\delta_{ij}(h_i-h_{i+1}),\ [e_{\bar{i}}, f_{\bar{j}} ]=\delta_{ij}(h_i+h_{i+1}), \\
       & [e_{\bar{i}}, f_j ]=\delta_{ij}(h_{\bar{i}}-h_{\ol{i+1}}),\ [e_i, f_{\bar{j}} ]=\delta_{ij}(h_{\bar{i}}-h_{\ol{i+1}});
  \end{split}
  \end{equation*}
  \begin{equation*}
 \mathrm{(QS5)}   \begin{split}
       [e_i,e_{\bar j}] = & [e_{\bar i },e_{\bar j}] =[f_i,f_{\bar j}] = [f_{\bar i },f_{\bar j}]=0 \quad \mathrm{for} \ |i-j|\neq 1,\\
        [e_i,e_j] = & [f_i,f_j] =0 \quad \mathrm{for} \ |i-j|> 1, \\
        [e_i,e_{i+1}] = & [e_{\bar i},e_{\ol {i+1}}],\ [e_i,e_{\ol{i+1}}] =  [e_{\bar i},e_{i+1}], \\
        [f_{i+1},f_{i}] = & [f_{\ol{i+1}},f_{\bar i}],\ [f_{i+1},f_{\bar i}]=[f_{\ol{i+1}},f_i];
    \end{split}
  \end{equation*}
  \begin{equation*}
  \mathrm{(QS6)}
     \begin{split}[e_i, [e_i, e_j ]]&=[e_{\bar i}, [e_i, e_j ]]=0,\ [ f_i, [ f_i, f_j ]]=[ f_{\bar i}, [ f_i, f_j ]]=0\quad  \mathrm{for} \  |i - j| = 1.
       \end{split}
  \end{equation*}
\end{Prop}

\subsection{Integral form of $\Un$}
Let $\Unz$ be the $\mbz$-subalgebra of $\Un$ generated by
$\pa {h_i} k$, $h_{\bar{i}}$, $e_j^{(k)}$, $f_j^{(k)}$, $e_{\bar{j}}$, $f_{\bar{j}}$ for $1\leq i \leq n$, $1\leq j \leq n-1$ and $k\in \mbn$, where
$$
e_j^{(k)}=\frac{e_j^k}{k!},\ f_j^{(k)}=\frac{f_j^k}{k!}\ \text{and} \ \bpa {h_i} k=\frac{h_i(h_i-1)\cdots (h_i-k+1)}{k!}.
$$
Throughout this paper, we take divided powers with negative indices to be zero.
Note that for $a\in \mbz$ and $k\in\mbn$ we have $\pa {h_i+a} k \in \Unz$ since $\pa {h_i+1} {k+1}=\pa {h_i} {k+1} +\pa {h_i} k$.

For $\la=(\la_1,\la_2,\ldots, \la_n) \in \mbnn$ and $D=(D_1,D_2,\ldots, D_n) \in \mbz_2^n$ let
\begin{equation*}\label{hla}
  \bpa h \la = \prod_{i=1}^{n} \bpa {h_i} {\la_i},\quad
   \bar h_D  = \prod_{i=1}^{n} h_{\bar i}^{D_i}.
\end{equation*}
{Similarly, for $\alpha\in\mbzn$ and $\nu\in\mbnn$, write $\binom{\alpha}{\nu}=\prod_i\binom{\alpha_i}{\nu_i}$.}
For the subset $\mbz_2$ of $\mbn$, let
$$
\Mn:=M_n(\mbn) \times M_n(\mbz_2).
$$

For an $n \times n$ matrix $X$, let $X=X^{-}+X^0+X^{+}$ be the decomposition of $X$ into lower triangular, diagonal, and upper triangular parts of $X$.
For $A= (A_0, A_1 ) \in \Mn$, let
$A^{+}= (A_0^{+}, A_1^{+} )$,
$A^-=(A_0^{-}, A_1^{-} )$, $A^0=(A_0^{0}, A_1^{0} )$, and define
\begin{equation}\label{eapfaf}
  \eap=\prod_{1 \leq i<j \leq n}\big(x_{i, j}^{ (a_{i j}^0 )} \bar{x}_{i, j}^{a_{i j}^1}\big), \quad \faf=\prod_{1 \leq i<j \leq n}\big(x_{j, i}^{ (a_{j i}^0 )} \bar{x}_{j, i}^{a_{j i}^1}\big),
\end{equation}
where $A_0=(a_{i j}^0), A_1=(a_{i j}^1)$, and the order in the products is specified  as follows. For $1\leq j\leq n-1$ let
$$
m_j(A^+)=\big(x_{j, j+1}^{ (a_{j, j+1}^0 )} \bar{x}_{j, j+1}^{a_{j, j+1}^1}\big) \cdots\big(x_{j, n}^{ (a_{j, n}^0 )} \bar{x}_{j, n}^{{a^1_{j,n}}}\big),\quad
m_j'(A^-)=\big(x_{n, j}^{ (a_{n, j}^0 )} \bar{x}_{n, j}^{a_{n, j}^1}\big) \cdots\big(x_{j+1, j}^{ (a_{j+1, j}^0 )} \bar{x}_{j+1, j}^{a_{j+1, j}^1}\big),
$$
and let
$$
\eap=m_{n-1}(A^+) \cdots m_1(A^+),\quad \faf=m_1'(A^-) \cdots m_{n-1}'(A^-).
$$
The following result was given in \cite[Prop. 3.3 (2)]{DW15}.
\begin{Prop}\label{basis of Unz}
The set
$
  \{\ttu_A:=\faf \bpa h {A_0^0} \bar{h}_{A_1^0}\eap \mid A \in \Mn \}
$
forms a $\mbz$-basis for the superalgebra $\Unz$.
\end{Prop}
\subsection{ The modified form $\dUn$}
Let
$
\Pi(n)=\left\{\alpha_i \mid 1\leq i \leq n-1\right\}$
where $\al_i=\bse_i-\bse_{i+1}$ and
$$
 \bse_i=(0,\cdots,0,\underset i1,0\cdots,0)\in\mbn^n.
$$
We have the following direct sum decomposition:
$
\Un=\bigoplus_{\nu \in \mbz \Pi(n)} \U_{\nu},
$
where $\U_{\nu}$ is defined by the conditions $\U_{\nu'} \U_{\nu''} \subseteq \U_{\nu'+\nu''}$ and $h_i, h_{\bar{i}} \in \U_{0}$, $e_j, e_{\bar{j}} \in \U_{\alpha_j}$, $f_j, f_{\bar{j}} \in \U_{-\alpha_j}$ for all $\nu', \nu'' \in \mbz \Pi(n)$, $1\leq i \leq n$ and $1 \leq j \leq n-1$.

Following \cite{Lubk}, we introduce the modified form of $\Un$ as follows.
Let
$$
\dUn=\bigoplus_{\la, \mu \in \mbzn}\Un/(\sum_{\bfj \in  {\mbnn}}(h^\bfj -\la^\bfj)\Un+\sum_{\bfj \in {\mbnn}}\Un(h^\bfj -\mu^\bfj)),
$$
where $h^\bfj =\prod_{1\leq i\leq n}h_i^{j_i}, \la^\bfj=\prod_{1\leq i\leq n}\la_i^{j_i}$.
Let
$$\pi_{\la, \mu}:\Un \rightarrow \Un/(\sum_{\bfj \in  {\mbnn}}(h^\bfj -\la^\bfj)\Un+\sum_{\bfj \in  {\mbnn}}\Un(h^\bfj -\mu^\bfj))
$$  be the canonical projection. The product in $\dUn$ is defined as follows. For $\la', \mu', \la'', \mu'' \in \mbzn$ with $\la'-\mu', \la''-\mu'' \in \mbz \Pi(n)$ and any $t \in \U_{\la'-\mu'}, s \in \U_{\la''-\mu''}$, define
$$
\pi_{\la', \mu'}(t) \pi_{\la'', \mu''}(s)= \begin{cases}\pi_{\la', \mu''}(ts), & \text { if } \mu'=\la'', \\ 0 & \text { otherwise. }\end{cases}
$$
Then $\dUn$ becomes an associative superalgebra with the above product. Moreover, the algebra $\dUn$ is naturally a $\Un$-bimodule via $t' \pi_{\la', \la''}(s) t''=\pi_{\la'+\nu', \la''-\nu''}\left(t' s t''\right)$ for $t' \in\U_{\nu'}, s \in \Un, t^{\prime \prime} \in \U_{\nu''}$ and $\la', \la'' \in \mbzn$.

Let $\dUnz$ be the $\mbz$-subalgebra of $\dUn$ generated by the elements $e_j^{(m)}   1_\la$, $e_{\bar j}  1_\la$, $f_j^{(m)}  1 _\la$, $f_{\bar j}  1_\la$ and $h_{\bar i}  1_\la$ for $1 \leqslant i \leqslant n, 1 \leqslant j \leqslant n-1$, $m \in \mathbb{N}$ and $\la\in\mbzn$, where $ 1_\la=\pi_{\la, \la}(1)$.


\subsection{The queer Schur superalgebra $\Qr$}
Let $V$ be the
vector superspace over $\mbq$ with dimension vector $\bfdim(V)=(n|n)$.
Fix a basis $\{v_1,\cdots,v_n\}$ for $V_0$ and a basis $\{v_{-1},\cdots,v_{-n}\}$ for $V_1$,  respectively.   There is a
natural action of $\frak{gl}(n| n)$ on $V$ given by left multiplication.
By restriction, $V$ is a $\qn$-module, and hence $V$ is a $\Un$-module.
The action on the tensor product $V^{\ot r}$ is given by
\begin{equation}\label{U-action}
\aligned
x.(v_{i_1}\otimes v_{i_2}\cdots\otimes v_{i_r})&=x.v_{i_1}\otimes v_{i_2}\cdots\otimes v_{i_r}+(-1)^{\hat x\hat v_{{i}_1}}v_{i_1}\otimes x.v_{i_2}\cdots\otimes v_{i_r}\\
&\quad \,+\cdots+(-1)^{\hat x(\hat v_{{i}_1}+\cdots+\hat v_{{i}_{r-1}})}  v_{i_1}\otimes v_{i_2}\cdots\otimes x. v_{i_r},
\endaligned
\end{equation}
for all homogeneous $x\in \qn$.
Thus we obtain a  superalgebra homomorphism:
\begin{equation}\label{def of phir}
\phr: \Un \rightarrow \End_\mbq (V^{\otimes r}).
\end{equation}
The algebra  $\Qr=\phr (\Un)$
is called the
queer Schur superalgebra.

Let $\sC_r$ denote the Clifford superalgebra generated by odd elements $c_1,\ldots,c_r$ subject to the relations
\begin{equation}\label{Clifford}
  c_i^2=1, c_ic_j=-c_jc_i, 1\leq i\neq j\leq r.
\end{equation}
The Sergeev superalgebra $\Ser$ is the associative superalgebra over $\mbq$ with the even generators $s_1, \ldots, s_{r-1}$ and the odd generators $c_1, \ldots, c_r$ subject to \eqref{Clifford} and the following additional relations: for $1 \leq i, i' \leq r-1$ and $1 \leq j \leq r$ with $\left|i-i'\right|>1$ and $j \neq i, i+1$,
\begin{equation}\label{HC}
  \begin{gathered}
s_i^2=1, \quad s_i s_{i'}=s_{i'} s_i, \quad s_i s_{i+1} s_i=s_{i+1} s_i s_{i+1}, \\
s_i c_j=c_j s_i, \quad s_i c_i=c_{i+1} s_i.
\end{gathered}
\end{equation}
 There is  a representation of $\Ser$ on $V^{\otimes r}$
defined in \cite[Lemma 2]{Ser85}. By   \cite[Th. 3.1]{Ser85},
we have
$
\Qr=\End_{\Ser}(V^{\otimes r}).
$
The following result was given in \cite[Th. 4.7]{DW15}.
\begin{Thm}
The kernel of  $\phr$ is the two sided ideal of $\Un$ generated by
 $h_1+h_2+\dots+h_n-r$
and
 $h_{\bar{i}}(h_{{i}}-1)\dots (h_{{i}}-r) \ \text{for}\  1\leq i\leq n.$
\end{Thm}

\subsection{Integral form of $\Qrz$}
For $r\in\mbn$ let   $\Qrz=\phr(\Unz).$
By abuse of notation, we shall denote  the images of  $\pa {h_i} k$, $h_{\bar i}$, $\eap$, $\faf$, etc., in $\Qrz$ by the same letters.

Let $\Serz$ be the $\mbz$-subalgebra of $\Ser$ generated by $\{c_i, s_j | 1 \leq i \leq r, 1 \leq j \leq r-1 \} $. Let $V_\mbz$ be the $\mbz$-submodule of $V$ spanned as a $\mbz$-module spanned by $\{v_1,\cdots,v_n,v_{-1},\cdots,v_{-n}\}$.
It was proved in \cite[Theorem 7.10]{GLL} that $\Qrz=\End_{\Serz}(V_\mbz^{\otimes r})$.

For $A=\left(A_0, A_1\right) \in \Mn$ with $A_0=(a_{i j}^0), A_1=(a_{i j}^1)$, and $a_{i j}=a_{i j}^0+a_{i j}^1$, define
$$
\begin{aligned}
\operatorname{ro}(A) & :=\left(\sum_j^n a_{1 j}, \ldots, \sum_j^n a_{n j}\right), \\
\operatorname{co}(A) & :=\left(\sum_j^n a_{j 1}, \ldots, \sum_j^n a_{j n}\right), \\
\bfsg(A) & :=\left(a_{11}+\sum_{j=2}^n\left(a_{1 j}+a_{j 1}\right), a_{22}+\sum_{j=3}^n\left(a_{2 j}+a_{j 2}\right), \ldots, a_{n n}\right) \\
& =\operatorname{co}\left(A_0^0\right)+\operatorname{co}\left(A_1^0\right)+\operatorname{ro}\left(A^{+}\right)+\operatorname{co}\left(A^{-}\right) .
\end{aligned}
$$
Let $\Mnr:= \{A= (A_0, A_1 )= ( (a_{i j}^0 ), (a_{i j}^1 ) ) \in \Mn\mid \sum_{i, j} (a_{i j}^0+a_{i j}^1 )=r \}.$
The following result was proved in \cite[Cor. 4.8]{DW15}.
\begin{Prop}\label{basisforQrz}
  The set
  $
  \big\{ \faf \bpa h {\bfsg(A)} \bar{h}_{A_1^0} \eap \mid A \in \Mnr \big\}
  $
  forms a $\mbz$-basis for $\Qrz$.
\end{Prop}

\section{The superalgebras $\Unk$ and $\dUnk$ }
\subsection{Presentation of $\Unk$}
Let $\mpK$ be a commutative ring with identity $1$. Then $\mpK$ can be naturally regarded as a $\mbz$-module.
For $c\in\mbz$ and $t\in\mbn$ we shall denote the image  of
$\big({c\atop t}\big)$ in $\mpK$ by the same letter.
Let  $\Unk=\Unz\ot_\mbz\mpK.$
For $x\in\Unz$  we  shall denote the images of $x$ in $\Unk$  by the same letter.
Let $\Unkp$ (resp. $\Unkm$) be the $\mpK$-subalgebra of $\Unk$ generated by
 $e_j^{(k)}$, $e_{\bar{j}}$, (resp. $f_j^{(k)}$, $f_{\bar{j}}$)  for  $1\leq j \leq n-1$ and $k\in \mbn$. Furthermore let
  $\Unkz$ be the $\mpK$-subalgebra of $\Unk$ generated by
$\pa {h_i} k$, $h_{\bar{i}}$  for $1\leq i \leq n$ and $k\in \mbn$.

\begin{Lem}\label{F+}
$(1)$
The superalgebra $\Unkp$ is isomorphic to the $\mpK$-superalgebra $\Vnp$
with the even generators
$x_{i,j}^{(m)}$ and the odd generators $\bar x_{i,j}$  $(1\leq i<j\leq n, m \in \mbn)$ subject to the relations (a1)-(a3) below:
\begin{itemize}
\item[(a1)]
$x_{i,j}^{(m)}x_{i,j}^{(s)}=\big({m+s\atop m}\big)x_{i,j}^{(m+s)},\quad
x_{i,j}^{(0)}=1,$\\
$
x_{i,j}^{(m)} x_{k,l}^{(s)}= \begin{cases} x_{k,l}^{(s)} x_{i,j}^{(m)}+\sum_{t=1}^{\min (m, s)} x_{k,l}^{(s-t)} x_{i,l}^{(t)} x_{i,j}^{(m-t)} & \text { if } i<j=k<l, \\
x_{k,l}^{(s)} x_{i,j}^{(m)}+\sum_{t=1}^{\min (m, s)} (-1)^t x_{k,l}^{(s-t)} x_{k, j}^{(t)} x_{i,j}^{(m-t)} & \text { if } k<l=i<j, \\
x_{k,l}^{(s)} x_{i,j}^{(m)} & \text { otherwise; }\end{cases}
$
\item[(a2)]
 $
x_{i,j}^{(m)} \bar{x}_{k,l}= \begin{cases}
\bar{x}_{k,l} x_{i,j}^{(m)}+ \bar{x}_{i,l} x_{i,j}^{(m-1)} & \text { if } i<j=k<l, \\
\bar{x}_{k,l} x_{i,j}^{(m)}- \bar{x}_{k,j} x_{i,j}^{(m-1)} & \text { if } k<l=i<j, \\
\bar{x}_{k,l} x_{i,j}^{(m)} & \text { otherwise; }\end{cases} \\
$
\item[(a3)]
$
\bar{x}_{i,j} \bar{x}_{k,l}= \begin{cases}
-\bar{x}_{k,l} \bar{x}_{i,j}+x_{i,l} & \text { if } i<j=k<l, \\
-\bar{x}_{k,l} \bar{x}_{i,j}+x_{k,j} & \text { if } k<l=i<j, \\
-\bar{x}_{k,l} \bar{x}_{i,j} & \text { otherwise. }\end{cases}
$
 {In addition, $\bar x_{i,j}^{\,2}=0$ for $i<j$.}
\end{itemize}
Here in (a3), $x_{i,l}=x_{i,l}^{(1)}$ for $i<l$.

$(2)$ The superalgebra $\Unkm$ is isomorphic to the $\mpK$-superalgebra
  $\Vnm$ with the even generators
$x_{j,i}^{(m)}$ and the odd generators $\bar x_{j,i}$  $(1\leq i<j\leq n, m \in \mbn)$ subject to the relations (b1)-(b3) below:
\begin{itemize}
\item[(b1)]
$x_{j,i}^{(m)}x_{j,i}^{(s)}=\big({m+s\atop m}\big)x_{j,i}^{(m+s)},\quad
x_{j,i}^{(0)}=1,$\\
$
x_{l,k}^{(s)}x_{j,i}^{(m)} = \begin{cases}  x_{j,i}^{(m)}x_{l,k}^{(s)}+\sum_{t=1}^{\min (m, s)} x_{j,i}^{(m-t)} x_{l,i}^{(t)} x_{l,k}^{(s-t)} & \text { if } i<j=k<l, \\
x_{j,i}^{(m)}x_{l,k}^{(s)}+\sum_{t=1}^{\min (m, s)} (-1)^t x_{j,i}^{(m-t)} x_{j,k}^{(t)} x_{l,k}^{(s-t)} & \text { if } k<l=i<j, \\
x_{j,i}^{(m)}x_{l,k}^{(s)} & \text { otherwise; }\end{cases}
$
\item[(b2)]$
\bar{x}_{l,k}x_{j,i}^{(m)} = \begin{cases}
x_{j,i}^{(m)}\bar{x}_{l,k} +  x_{j,i}^{(m-1)}\bar{x}_{l,i} & \text { if } i<j=k<l, \\
x_{j,i}^{(m)}\bar{x}_{l,k} -  x_{j,i}^{(m-1)} \bar{x}_{j,k}& \text { if } k<l=i<j, \\
x_{j,i}^{(m)}\bar{x}_{l,k}& \text { otherwise; }\end{cases} \\
$
\item[(b3)]
$
\bar{x}_{l,k}\bar{x}_{j,i} = \begin{cases}
-\bar{x}_{j,i}\bar{x}_{l,k} + x_{l,i} & \text { if } i<j=k<l, \\
-\bar{x}_{j,i}\bar{x}_{l,k} +x_{j,k} & \text { if } k<l=i<j, \\
-\bar{x}_{j,i}\bar{x}_{l,k}  & \text { otherwise.}\end{cases}
$
 {In addition, $\bar x_{j,i}^{\,2}=0$ for $i<j$.}
\end{itemize}
Here in (b3) $x_{l,i}=x_{l,i}^{(1)}$ for $i<l$.

$(3)$
The superalgebra $\Unkz$ is isomorphic to the $\mpK$-superalgebra
$\Vnz$ with the even generators
$\pa {h_i+c} t$ and the odd generators $h_{\bar i}$  $(1\leq i \leq n,\ c \in \mbz,\ t \in \mbn)$ subject to the relations (c1)-(c3) below:
\begin{itemize}
\item[(c1)] the generators $\pa {h_i+c} t$ commute with each other,\\
$\pa {h_i+c} 0=1$,\quad
$
\pa {h_i} t \pa {h_i -t}{t'}=\pa{t+t'} t \pa {h_i} {t+t'} \quad(t, t^{\prime} \geq 0),
$\\
$
\pa {h_i +c+1} t =\pa {h_i+c} t +\pa {h_i+c} {t-1} \quad(t \geq 1);
$
\item[(c2)]
$\pa{h_i+c}{t}h_{\bar j}=h_{\bar j}\pa{h_i+c}{t};$
\item[(c3)]
$h_{\bar i}^2=h_i,$\quad $h_{\bar i}h_{\bar j}={-h_{\bar j}h_{\bar i}} \quad (i\neq j).$
\end{itemize}
\end{Lem}
\begin{proof}
By \cite[Prop. 3.2]{DW15} there is a surjective superalgebra homomorphism $$F^+:\Vnp\ra\Unkp\ (\text{resp. } F^-:\Vnm\ra\Unkm)$$
such that $F^+(x_{i,j}^{(m)})=x_{i,j}^{(m)}$, $F^+(\bar x_{i,j})=
\bar x_{i,j}$ (resp. $F^-(x_{j,i}^{(m)})=x_{j,i}^{(m)}$, $F^-(\bar x_{j,i})=
\bar x_{j,i}$) for $1\leq i<j\leq n$ and $m \in \mbn$.
Furthermore, there is superalgebra homomorphism $F^0:\Vnz\ra\Unkz$
such that $F^0(\pa {h_i+c} t)=\pa {h_i+c} t$, $F^0(h_{\bar i})=
h_{\bar i}$  for  $1\leq i \leq n,\ c \in \mbz,\ t \in \mbn$.

It is easy to see that $\Vnp$ (resp. $\Vnm$) is spanned by the set $\{\eap\mid
A\in\Mn,\,A^-=A^0=0\}$ (resp. $\{\faf\mid
A\in\Mn,\,A^+=A^0=0\}$).
In a way similar to the proof of \cite[Prop. 2.14]{Lu90} we can show that
$\Vnz$ is spanned by the set $\{\pa h {A_0^0} \bar{h}_{A_1^0}\mid A \in \Mn,\,A^+=A^-=0\}$.
Hence by Proposition \ref{basis of Unz} we conclude that $F^+$, $F^-$ and $F^0$ are all superalgebra isomorphisms.
\end{proof}

\begin{Prop}\label{F}
The superalgebra $\Unk$ is isomorphic to the $\mpK$-superalgebra
$\Vn$ with the even generators
$x_{i,j}^{(m)}$, $\pa {h_i+c} t$ and the odd generators $\bar x_{i,j}$, $h_{\bar i}$ ($1\leq i \neq j \leq n$, $c \in \mbz$, $m, t \in \mbn$)
 subject to the
relations (a1)-(a3), (b1)-(b3), (c1)-(c3) together with the relations (d1)-(d7) below:
\begin{itemize}
\item[(d1)]
$
x_{i,i+1}^{(m)} x_{j+1,j}^{(s)}=x_{j+1,j}^{(s)} x_{i,i+1}^{(m)}+\dt_{i,j}\sum\limits_{t=1}^{\min (m,s)} x_{i+1,i}^{(s-t)}\bpa{h_i-h_{i+1}-m-s+2t}{t} x_{i,i+1}^{(m-t)};
$
\item[(d2)]
$\bar x_{i,i+1} \bar x_{j+1,j}=-\bar x_{j+1,j} \bar x_{i,i+1}+\dt_{i,j}(h_i+h_{i+1});$
\item[(d3)]
$ x_{i,i+1}^{(m)} \pa {h_j+c} t =\pa {h_j+c-m(\delta_{i,j}-\delta_{i+1,j})} t x_{i,i+1}^{(m)},$\\
$x_{i+1,i}^{(m)} \pa {h_j+c} t =\pa {h_j+c+m(\delta_{i,j}-\delta_{i+1,j})} t x_{i+1,i}^{(m)};
$
\item[(d4)]
$ \bar x_{i,i+1} \pa {h_j+c} t =\pa {h_j+c-(\delta_{i,j}-\delta_{i+1,j})} t \bar x_{i,i+1},$\\
$\bar x_{i+1,i} \pa {h_j+c} t =\pa {h_j+c+(\delta_{i,j}-\delta_{i+1,j})} t \bar x_{i+1,i};
$
\item[(d5)]
$
x_{i,i+1}^{(m)} \bar x_{j+1,j} = \bar x_{j+1,j} x_{i,i+1}^{(m)}+\dt_{i,j}((h_{\bar i}-h_{\ol{i+1}})x_{i,i+1}^{(m-1)} - \bar x_{i,i+1}x_{i,i+1}^{(m-2)}),$\\
$x_{i+1,i}^{(m)} \bar x_{j,j+1} = \bar x_{j,j+1} x_{i+1,i}^{(m)}+\dt_{i,j}((h_{\ol{i+1}}-h_{\bar i})x_{i+1,i}^{(m-1)} - \bar x_{i+1,i}x_{i+1,i}^{(m-2)});
$
\item[(d6)]
$ x_{i,i+1}^{(m)} h_{\bar j} =h_{\bar j} x_{i,i+1}^{(m)}-(\delta_{i,j}-\delta_{i+1,j})\bar x_{i,i+1} x_{i,i+1}^{(m-1)},$\\
$x_{i+1,i}^{(m)} h_{\bar j} =h_{\bar j}x_{i+1,i}^{(m)}+(\delta_{i,j}-\delta_{i+1,j})\bar x_{i+1,i} x_{i+1,i}^{(m-1)};
$
\item[(d7)]
$ \bar x_{i,i+1} h_{\bar j} =-h_{\bar j} \bar x_{i,i+1}+ (\delta_{i,j}+\delta_{i+1,j})  x_{i,i+1},$\\
$\bar x_{i+1,i} h_{\bar j} =-h_{\bar j}\bar x_{i+1,i}+ (\delta_{i,j}+\delta_{i+1,j})  x_{i+1,i}.
$
\end{itemize}
Here in (d1)
$$\bpa{h_i-h_{i+1}+c}{t}=\sum_{0\leq j\leq t }
\bpa{c}{t-j}\bpa{h_i-h_{i+1}}{j},$$
and
$$\bpa{h_i-h_{i+1}}{j}=\sum_{0\leq k\leq j}
(-1)^{j-k}\bpa{h_i}{k}\bpa{h_{i+1}+j-k-1}
{j-k},$$
in (d7) $x_{i,i+1}=x_{i,i+1}^{(1)}$ and $x_{i+1,i}=x_{i+1,i}^{(1)}$.
\end{Prop}
\begin{proof}
By \cite[Prop. 3.2]{DW15} there is a surjective superalgebra homomorphism  $F:\Vn\ra\Unk$
such that $F(x_{i,j}^{(m)})=x_{i,j}^{(m)}$, $F(\bar x_{i,j})=
\bar x_{i,j}$, $F(\pa {h_i+c} t)=\pa {h_i+c} t$, $F(h_{\bar i})=
h_{\bar i}$
for $1\leq i\not=j\leq n$, $m \in \mbn$, $c \in \mbz$ and $t \in \mbn$.

We have obvious $\mpK$-superalgebra homomorphisms $G^+:\Vnp\ra \Vn$, $G^-:\Vnm\ra \Vn$, $G^0:\Vnz\ra \Vn$  (identity on generators).
By Lemma \ref{F+} we conclude that $G^+(\Vnp)$ (resp. $G^-(\Vnm)$ ) is generated by the elements $x_{i,i+1}^{(m)}$ and $\bar x_{i,i+1}$ (resp. $x_{i+1,i}^{(m)}$ and $\bar x_{i+1,i}$) for $1\leq i\leq n-1$ and $m\in\mbn$. Therefore $\Vn=G^-(\Vnm)G^0(\Vnz)G^+(\Vnp)= {\spann_\mpK}\{\faf \pa h {A_0^0} \bar{h}_{A_1^0}\eap \mid A \in \Mn \}$. Consequently by Proposition \ref{basis of Unz} we conclude that $F$ is a superalgebra isomorphism.
\end{proof}

\subsection{Presentation of the modified form $\dUnk$}
Let $\dUnk=\dUnz\ot_\mbz\mpK.$
For $x\in\dUnz$ we  shall denote the images of $x$ in $\dUnk$ by the same letter.

Let $\tUnkp$ (resp. $\tUnkm$)  be the $\mpK$-subalgebra of $\Unk$
generated by $e_j^{(k)}$, $e_{\bar{j}}$, $h_{\bar{i}}$ (resp. $f_j^{(k)}$, $f_{\bar{j}}$, $h_{\bar{i}}$) for $1\leq i\leq n$, $1\leq j<n$ and $k\in\mbn$.
For $\nu\in\mbz\Pi(n)$ let
$$\tUn_{\mpK,\nu}^{+,0}=\tUnkp\cap\U_{\mpK,\nu},\quad \tUn_{\mpK,\nu}^{-,0}=\tUnkm\cap\U_{\mpK,\nu},$$
where
$\Unknu=(\U_{\nu}\cap\Unz)\ot_\mbz\mpK.$
The following result can be proved in a way similar to the proof of \cite[31.1.3]{Lubk}.
\begin{Lem}\label{dUnk}
The superalgebra $\dUnk$ is the superalgebra over $\mpK$ generated by the symbols
$x1_\la x'$, $x'1_\la x$ with $x\in\tUn^{+,0}_{\mpK,\nu}$ and $x'\in\tUn^{-,0}_{\mpK,\nu'}$ for $\la\in\mbzn$, $\nu,\nu'\in\mbz\Pi(n)$,  subject to the following relations
\begin{itemize}
\item[(e1)] $e_i^{(a)}1_\la f_j^{(b)}=f_j^{(b)}1_{\la+a\al_i+b\al_j}e_i^{({a})}$ for $i\not=j;$\\
 $e_i^{(a)}1_{-\la}f_i^{(b)}=\sum_{t\geq 0}\big({{a+b-\la_i+\la_{i+1}}\atop t}\big)
f_i^{(b-t)}1_{-\la+(a+b-t)\al_i}e_i^{(a-t)};$\\
 $f_i^{(b)}1_{\la}e_i^{(a)}=\sum_{t\geq 0}\big({{a+b-\la_i+\la_{i+1}}\atop t}\big)
e_i^{(a-t)}1_{\la-(a+b-t)\al_i}f_i^{(b-t)};$
\item[(e2)] $e_i^{(m)}1_{\la-\al_j}f_{\bar j}-f_{\bar j}1_{\la+m\al_i}
e_i^{(m)}=\dt_{i,j}((h_{\bar i}-h_{\ol{i+1}})e_i^{(m-1)}1_\la-e_{\bar i}e_i^{(m-2)}1_\la);$\\
 $e_{\bar i}1_{\la-m\al_j}f_{j}^{(m)}-f_{j}^{(m)}1_{\la+\al_i}
e_{\bar i}=\dt_{i,j}((h_{\bar i}-h_{\ol{i+1}})1_{\la-(m-1)\al_i}f_i^{(m-1)}+1_{\la-(m-1)\al_i}f_{\bar i}f_i^{(m-2)});$
\item[(e3)] $e_{\bar i}1_{\la-\al_j}f_{\bar j}+f_{\bar j}1_{\la+\al_i}e_{\bar i}=\dt_{i,j}
(\la_i+\la_{i+1})1_\la;$
\item[(e4)] $x1_\la=1_{\la+\nu}x$, $x'1_\la=1_{\la-\nu}x'$ for $x\in\tUn^{+,0}_{\mpK,\nu},$ $x'\in\tUn^{-,0}_{\mpK,-\nu};$
\item[(e5)] $(x1_{\la})(1_{\la'}x')=\dt_{\la,\la'}x1_{\la} x'$,
$(x'1_{\la})(1_{\la'}x)=\dt_{\la,\la'}x'1_{\la} x$ for $x\in\tUn^{+,0}_{\mpK,\nu},$ $x'\in\tUn^{-,0}_{\mpK,\nu'};$
\item[(e6)] $(x1_{\la})(1_{\la'}y)=\dt_{\la,\la'}1_{\la+\nu}(xy)$,
$(x'1_{\la})(1_{\la'}y')=\dt_{\la,\la'}1_{\la-\nu}(x'y')$ for
$x\in\tUn_{\mpK,\nu}^{+,0}$, $y\in\tUn_{\mpK,\mu}^{+,0}$,
$x'\in\tUn_{\mpK,-\nu}^{-,0}$, $y'\in\tUn_{\mpK,-\mu}^{-,0};$
\item[(e7)] $(rx+r'y)1_{\la}=rx1_\la+r'y1_\la,$ $(rx'+r'y')1_{\la}=rx'1_\la+r'y'1_\la$
    for
$x,y\in\tUn_{\mpK,\nu}^{+,0}$,
$x',y'\in\tUn_{\mpK,-\nu}^{-,0}$  and $r,r'\in\mpK$.
\item[ {(e8)}]  {$h_{\bar i}^{\,2}1_\lambda=\lambda_i1_\lambda$ for $1\le i\le n$ and $\lambda\in\mbzn$.}
\end{itemize}
\end{Lem}

\subsection{ {The classical Frobenius morphism}}
By Proposition \ref{F} we obtain the following result.

\begin{Prop}\label{Frobenius morphism}
There is a natural $\Fp$-algebra homomorphism (Frobenius morphism)
$\sfF:\UnFp\ra\UnFp$
such that
$$\sfF(x_{i,j}^{(m)})=
\begin{cases}
x_{i,j}^{(m/p)}&\text{if $p|m$}\\
0&\text{otherwise,}
\end{cases}
\sfF(\bpa {h_i} t)=
\begin{cases}
\bpa {h_i} {t/p}&\text{if $p|t$}\\
0&\text{otherwise,}
\end{cases}
$$
and $\sfF(\bar x_{i,j})=0$, $\sfF(h_{\bar i})=0$ for $1\leq i \neq j \leq n$, $m, t \in \mbn$.
\end{Prop}

\section{Presentations of the queer Schur superalgebra $\Qrk$}
\subsection{The auxiliary algebra $\Knr$}
Let
$ \Lanr=\{\la=(\la_1,\ldots,\la_n)\in \mbnn \mid \sigma(\la)=r\}$, where
$\sg(\la)=\sum_{i=1}^{n}\la_i$.
For $r\in\mbn$, let $$\Knr=\Unz/I_r,$$
where $I_r$ is the two-sided ideal of $\Unz$ generated by the elements
$$
1-\sum_{\nu\in\Lanr}\bpa h \nu,\quad  \bpa {h_i}{t}\bpa h\la -\bpa {\la_i}{t}\bpa h\la,
\quad h_{\bar{i}}\bpa h\mu
$$
for $t \in \mbn$, $1\leq i\leq n$ and $\la,\mu \in \Lanr$ with $\mu_i=0$.
We will prove in Theorem \ref{ker1} that $\Knr$ is isomorphic to the integral queer Schur algebra $\Qrz$.

\subsection{Basic identities in $\Knr$}
By abuse of notation, we shall denote  the images of $x_{i,j}^{(m)}$, $\bar x_{i,j}$,
 $\pa {h_i} k$, $h_{\bar i}$, $\eap$, $\faf$, etc. in $\Knr$ by the same letters.
By definition, we have the following result in $\Knr$.
\begin{Lem}
There is an unique superalgebra anti-automorphism $\tau$ on $\Knr$ such that
$\tau(x_{i,j}^{(m)})=x_{j,i}^{(m)}$,
$\tau(\bar x_{i,j})=\bar x_{j,i}$, $\tau(\pa {h_i} m)=\pa {h_i} m$ and $\tau(h_{\bar i})=h_{\bar i}$
for $1\leq i\not=j\leq n$  and $m\in\mbn$.
\end{Lem}

Let $\leq$ be the partial order on $\mbnn$ defined by setting, for $\la,\mu\in\mbnn$,
$\la\leq\mu$ if and only if $\la_i\leq\mu_i$ for $1\leq i\leq n$.
We say that $\la<\mu$ if $\la \leqslant \mu$ and $\la \neq \mu$.

\begin{Lem}\label{hlahmu}
The following formulas hold in $\Knr$.
\begin{itemize}
  \item [(1)]For $\nu \in \mbnn$ with $\sigma(\nu)>r$, we have $\pa h\nu=0$.
  \item [(2)]For $\la,\mu \in \Lanr$, we have $\pa h\la \pa h\mu=\delta_{\la,\mu}\pa h\la.$
\end{itemize}
\end{Lem}
\begin{proof}
By definition we have
\begin{equation}\label{sum of hla}
1=\sum_{\al\in\Lanr}\bpa h \al,\quad
\bpa{h_i}t\bpa h\bt=\bpa{\bt_i}t\bpa h\bt
\end{equation}
for $\bt\in\Lanr$, $t\in\mbn$ and $1\leq i\leq n$. Hence we have
$$
\bpa h\nu=\bpa h\nu \sum_{\al\in\Lanr}\bpa h \al=\sum_{\al\in\Lanr\atop\al\geq\nu}\bpa \al \nu \bpa h \al=\sum_{\al\in\Lanr\atop\sg(\al)\geq\sg(\nu)>r}\bpa \al \nu \bpa h \al=0.
$$
and
$$\bpa h\la \bpa h\mu=\bpa \la \mu \bpa h\la=\delta_{\la,\mu}\bpa h\la.$$
The proof is completed.
\end{proof}

\begin{Lem}\label{h+a;k}
For $\la \in \Lanr$, $1\leq i \leq n$ and $a, k\in \mbn$, we have in $\Knr$, $\pa {h_i\pm a} k \pa h \la = \pa {\la_i\pm a} k \pa h \la$.
\end{Lem}
\begin{proof}
We proceed by induction on $a+k$. The case where $a+k=0$ is trivial.
Assume now that $a+k>0$. If $a=0$ then by definition we have
$\pa {h_i } k \pa h \la = \pa {\la_i } k \pa h \la$. If $a>0$ then
we have
\begin{equation*}
\begin{split}
 \bpa {h_i+ a} k  & =  \bpa {h_i+ a-1} k+\bpa {h_i+ a-1} {k-1} ,\quad
 \bpa {h_i- a} k   =  \bpa {h_i- (a-1)} k-\bpa {h_i-a} {k-1}.
\end{split}
\end{equation*}
Hence
by the induction hypothesis, we have
  \begin{equation*}
  \begin{split}
     \bpa {h_i+ a} k \bpa h \la
       & =\left(\bpa {\la_i+ a-1} k+\bpa {\la_i+ a-1} {k-1}\right) \bpa h \la  =\bpa {\la_i+ a} k \bpa h \la, \\
     \bpa {h_i- a} k \bpa h \la
       & =\left(\bpa {\la_i- (a-1)} k-\bpa {\la_i-a} {k-1}\right) \bpa h \la  =\bpa {\la_i- a} k \bpa h \la.
  \end{split}
  \end{equation*}
  The proof is completed.
\end{proof}

\begin{Lem}\label{laj<m}
  Let $\la \in \Lanr, 1\leq i \neq j \leq n, m\in \mbn$. If $\la_j<m$ then we have
  in $\Knr$,
   $
  x_{i,j}^{(m)} \bpa h \la=\bpa h \la x_{j,i}^{(m)} =0.
  $
\end{Lem}
\begin{proof}
  By \cite[Proposition 3.2(5)]{DW15}, we have
  $$
  x_{i, j}^{(m)} h_k=\left(h_k-m(\delta_{i,k}-\delta_{j,k})\right) x_{i, j}^{(m)}.
  $$
  It follows that, for $a \in \mbz, b \in \mbn$
  \begin{equation}\label{xijhla}
     x_{i,j}^{(m)}\bpa {h_k+a} b =\bpa {h_k+a-m(\delta_{i,k}-\delta_{j,k})} b x_{i,j}^{(m)}.
  \end{equation}
Hence by Lemma \ref{h+a;k} we have
  $$
  x_{i,j}^{(m)} \bpa h \la=x_{i,j}^{(m)}\prod_{k\neq i,j} \bpa {h_k} {\la_k}  \bpa {h_i+m} {\la_i+m}\bpa h \la =\bpa h {\la+m\bse_i-\la_j \bse_j} x_{i,j}^{(m)} \bpa h \la.
  $$
If $\la_j<m$ then we have $\sigma (\la+m\bse_i-\la_j \bse_j)>r$.
Therefore by Lemma \ref{hlahmu}(1), we have $x_{i,j}^{(m)} \pa h \la=0$.
  Consequently, we have $\pa h \la x_{j,i}^{(m)} =\tau(x_{i,j}^{(m)} \pa h \la)=0$.
\end{proof}
For $i\neq j$, let $ \alpha_{i,j}=\bse_i-\bse_j$.
\begin{Lem}\label{laj>=m}
  Let $\la, \mu \in \Lanr, 1\leq i \neq j \leq n, m\in \mbn$.
 If $\la_j\geq m$ then we have in $\Knr$.
  $  x_{i,j}^{(m)} \pa h \la=\pa h {\la+m\alpha_{i,j}} x_{i,j}^{(m)}.  $
\end{Lem}
\begin{proof}
By \eqref{xijhla} we have
$$     x_{i,j}^{(m)} \bpa h \la  = \prod_{k\neq i,j} \bpa {h_k} {\la_k} \bpa {h_i-m} {\la_i} \bpa {h_j+m} {\la_j} x_{i,j}^{(m)}.$$
Hence  by \eqref{sum of hla}, Lemma \ref{h+a;k} and \ref{laj<m} we have
  \begin{equation*}
  \begin{split}
     x_{i,j}^{(m)} \bpa h \la
       & =\sum_{\nu \in \Lanr\atop\nu_i\geq m}\prod_{k\neq i,j} \bpa {h_k} {\la_k} \bpa {h_i-m} {\la_i} \bpa {h_j+m} {\la_j} \bpa h \nu x_{i,j}^{(m)}\\
 & =\sum_{\nu \in \Lanr \atop \nu_i\geq m} \bpa {\nu-m\alpha_{i,j}} \la \bpa h \nu x_{i,j}^{(m)}.
   \end{split}
\end{equation*}
If $\nu\in \Lanr$ with $\nu_i\geq m$ and $\pa {\nu-m\alpha_{i,j}} \la\not=0$
then we have $\nu-m\alpha_{i,j}\geq\la$. Therefore, since $\la\in\Lanr$, we have $\nu-m\alpha_{i,j}=\la$. Consequently we have
$ x_{i,j}^{(m)} \bpa h \la
=\bpa h {\la+m\alpha_{i,j}} x_{i,j}^{(m)}.$
The assertion follows.
\end{proof}

By Lemma \ref{laj<m} and \ref{laj>=m} we obtain the following result.

\begin{Lem}\label{xijm h la}
Let $\la \in \Lanr$, $1\leq i \neq j \leq n$ and $m\in \mbn$. Then we have
in $\Knr$,
\begin{equation*}
\begin{split}
x_{i,j}^{(m)} \bpa h \la=
\begin{cases}\pa h {\la+m\al_{i,j}} x_{i,j}^{(m)}&\text{if $\la+m\al_{i,j}\in\Lanr$}\\
0&\text{otherwise},\\
\end{cases}\\
\bpa h \la x_{i,j}^{(m)} =
\begin{cases}x_{i,j}^{(m)}\pa h {\la-m\al_{i,j}} &\text{if $\la-m\al_{i,j}\in\Lanr$}\\
0&\text{otherwise}.\\
\end{cases}
\end{split}
\end{equation*}
\end{Lem}

\begin{Lem}\label{barxijhla}
  Let $\la \in \Lanr, 1\leq i \neq j \leq n$. Then  we have in $\Knr$,
    \begin{equation*}
    \begin{split}
       \bar x_{i,j} \bpa h \la & = \begin{cases}
                                     \bpa h {\la+\alpha_{i,j}} \bar x_{i,j}, & \mbox{if } \la+\alpha_{i,j} \in \Lanr \\
                                      0, & \mbox{otherwise},
                                    \end{cases}\\
       \bpa h \la \bar x_{i,j} & = \begin{cases}
                                     \bar x_{i,j} \bpa h {\la-\alpha_{i,j}}, & \mbox{if } \la-\alpha_{i,j} \in \Lanr \\
                                      0, & \mbox{otherwise},
                                    \end{cases}\\
       h_{\bar{i}}\bpa h \la &= \bpa h \la h_{\bar{i}}.
    \end{split}
  \end{equation*}
\end{Lem}
\begin{proof}
By \cite[Proposition 3.2(5)]{DW15}, we have
  $
  \bar{x}_{i, j} h_k=\left(h_k-(\delta_{i,k}-\delta_{j,k})\right) \bar{x}_{i, j}.
  $
It follows that
  \begin{equation}\label{barxijhk}
    \bar x_{i,j} \bpa {h_k+a} b=\bpa {h_k+a-\delta_{i,k}+\delta_{j,k}} b \bar x_{i,j}
  \end{equation}
 for $a\in \mbz$, $b\in \mbn $ and $1\leq k\leq n$.
If $\la_j =0$ then by Lemma \ref{h+a;k} and \eqref{barxijhk} we have
  $$
  \bar x_{i,j}\bpa h \la=\bar x_{i,j}\prod_{k\neq i,j} \bpa {h_k} {\la_k}  \bpa {h_i+1} {\la_i+1}\bpa h \la =\bpa h {\la+\bse_i} \bar x_{i,j} \bpa h \la.
  $$
Hence by Lemma \ref{hlahmu}(1), we have $\bar x_{i,j}\pa h \la=0$ since $\sigma (\la+\bse_i)=r+1>r$.
It follows that
\begin{equation}\label{hlaxji=0}
 \bpa h \la \bar x_{j,i} =\tau(\bar x_{i,j} \bpa h \la)=0 .
\end{equation}

Assume now $\la_j > 0$. By \eqref{sum of hla}, \eqref{barxijhk} and Lemma  \ref{h+a;k}, we have
  \begin{equation*}
  \begin{split}
  \bar x_{i,j} \bpa h \la &= \prod_{k\neq i,j}\bpa {h_k} {\la_k}\bpa {h_i-1} {\la_i}\bpa {h_j+1} {\la_j} \bar x_{i,j}\\
       & =\sum_{\mu \in \Lanr}\prod_{k\neq i,j} \bpa {h_k} {\la_k} \bpa {h_i-1} {\la_i} \bpa {h_j+1} {\la_j} \bpa h \mu \bar x_{i,j}\\
       & =\sum_{\mu \in \Lanr} \bpa {\mu-\alpha_{i,j}} \la \bpa h \mu \bar x_{i,j}.
  \end{split}
  \end{equation*}
Hence by \eqref{hlaxji=0}   we have
$$  \bar x_{i,j} \bpa h \la=\sum_{\mu \in \Lanr\atop\mu_i\geq 1} \bpa {\mu-\alpha_{i,j}} \la \bpa h \mu \bar x_{i,j}=\sum_{\mu \in \Lanr \atop \mu-\alpha_{i,j} \geq \la} \bpa {\mu-\alpha_{i,j}} \la \bpa h \mu \bar x_{i,j}.$$
If $\mu \in \Lanr$ with $\mu-\alpha_{i,j} \geq \la$ then
we have $\mu-\alpha_{i,j} =\la$ since $\la\in\Lanr$. Therefore we have
\begin{equation*}
  \bar x_{i,j} \bpa h \la =\bpa h {\la+\alpha_{i,j}} \bar x_{i,j}.
\end{equation*}
This implies that
$$\bpa h \la \bar x_{j,i} =\tau\big(\bar x_{i,j} \bpa h \la\big)=\tau\big(\bpa h {\la+\alpha_{i,j}} \bar x_{i,j}\big)= \bar x_{j,i} \bpa h {\la-\alpha_{j,i}}. $$
Furthermore by  Proposition \ref{Un} (QS1) we have  $h_{\bar{i}}\pa h \la = \pa h \la h_{\bar{i}}$. The proof is completed.
\end{proof}

For simplicity, we set $\pa h\la=0$ if $\la_i<0$ for some $1\leq i\leq n$.
By Lemma \ref{xijm h la} and \ref{barxijhla} we obtain the following result.
\begin{Lem}\label{eap hla}
For $A\in\Mn$ and $\la\in\mbzn$ with $ \sum_{1\leq i\leq n}\la_i=r$ we have in $\Knr$
\begin{equation*}
\begin{split}
 \eap\bpa h\la& =\bpa h {\la+\ro(A^+)-\co(A^+)}\eap,\\
   \faf\bpa h\la& =\bpa h {\la+\ro(A^-)-\co(A^-)}\faf.
\end{split}
\end{equation*}
\end{Lem}

\subsection{A filtration by degree}

We define the degree of the generators $x_{i, j}^{(m)}, \bar{x}_{i,j}, h_{\bar{i}},\pa {h_i} m$ for $\Unz$ via
$$
\deg (x_{i, j}^{(m)})=m|j-i|, \quad \deg(\bar{x}_{i, j})=|j-i|, \quad \deg(h_{\bar{i}})=1, \quad \deg(\bpa {h_i} m)=0,
$$
for $1 \leq i \neq j \leq n, m \in \mbn$. For a basis element  $\ttu_A:=\faf \pa h {A_0^0} \bar{h}_{A_1^0}\eap$ with $A=(A_0,A_1)\in \Mn$, its degree is given by
$$
\deg(\ttu_A)=\deg(A):=a_{11}^1+\ldots +a_{nn}^1+\sum_{1\leq i\neq j\leq n}a_{ij}|i-j|,
$$
where $A_0=(a_{i,j}^0)$, $A_1=(a_{i,j}^1)$ and $a_{i,j}=a_{i,j}^0+a_{i,j}^1$.

Let $\frak M$ be the set of the monomials in $x_{i,j}^{(m)},\bar x_{i,j},  h_{\bar i}, \pa h \la$. If $\frak m \in \frak M \han \Unz$, then by Proposition \ref{basis of Unz}, $\frak m$ can be uniquely written as $\mbz$-linear combinations of $\ttu_A$ with $A\in \Mn$. We define $\deg (\frak m)$ to be the highest degree of the terms $\ttu_A$ appearing in $\frak m$.
Note that for any two monomials $\frak m_1, \frak m_2 \in \frak M$, we have $\deg(\frak m_1  \frak m_2)\leq \deg(\frak m_1)+\deg(\frak m_2)$.

Let
\begin{equation}\label{Mn'}
 \Mn'=\{A=(A_0|A_1) \in \Mn \mid a_{i,i}^0=0,\,1\leq i\leq n\} .
\end{equation}
For $A\in\Mn'$ and $\la\in\Lanr$ let
$$\ttm_{A,\la}=\faf \bpa h \la \bar{h}_{A_1^0} \eap\in\Knr.$$
For $k \in \mbn$, let
$\mathcal W_k$ be the $\mbz$-submodule of $\Knr$ spanned as a $\mbz$-module by the elements $\ttm_{A,\la}$ with $A\in \Mn'$, $\deg(A)\leq k$ and $\la \in \Lanr .$
 {Put $\mathcal W_{-1}=0$.}

\begin{Lem}\label{monomial}
 $(1)$
Let $0\not=\frak m \in \frak M$. Then we have, in $\Knr$,  $\frak m \in \mathcal W_{\deg (\frak m)}$.

 $(2)$ Let $A \in \Mn'$ with $\deg (A)=k$. Then we have in $\Knr$
  $$
  \faf \bar h_{A_1^0} \eap \equiv \pm \eap \bar h_{A_1^0} \faf \mod \mathcal W_{k-1}.
  $$
\end{Lem}
\begin{proof}
By Proposition \ref{basis of Unz} and \cite[Prop. 3.2]{DW15}, we conclude that,
in $\Unz$, $\frak m$ is a $\mbz$-linear combination of $\ttu_A$ for $A\in \Mn$ with $\deg (A) \leq \deg (\frak m)$.
Furthermore by \eqref{sum of hla} we have in $\Knr$
\begin{equation}\label{h A00}
\bpa h {A_0^0}=\sum_{\la \in \Lanr}\bpa h {A_0^0}\bpa h\la=\sum_{\la \in \Lanr}\bpa \la {A_0^0} \bpa h\la.
\end{equation}
Therefore we have $\frak m \in \mathcal W_{\deg (\frak m)}.$ The assertion (1) follows.
The assertion (2) follows from \cite[Rem. 3.4]{DW15}.
\end{proof}

\subsection{Spanning set for $\Knr$}
Let $\frak M_r=\{\ttm_{A,\la}  \mid
A\in\Mn',\,\la\in\Lanr,\,\la\geq\bfsg(A)\}$.

\begin{Prop}\label{reduction}
The algebra $\Knr$ is spanned as a $\mbz$-module by the elements in $\frak M_r$.
\end{Prop}
\begin{proof}
Let $\Knr'$ be the $\mbz$-submodule of $\Knr$ generated as a $\mbz$-module by the elements in $\frak M_r$.
By Proposition \ref{basis of Unz} and \eqref{h A00}, we see that the algebra $\Knr$ is generated as a $\mbz$-module by the elements $\ttm_{A,\la}$ with $A\in\Mn'$ and $\la\in\La(n,r)$. Therefore, to prove the proposition, we have to show that if $\la\in\La(n,r)$ and $\la_i< \sg_i(A)$ for some $i$, then
$\ttm_{A,\la}\in\Knr'$.
We proceed by induction on $\deg(A)$.
If $\deg(A)=0$, then we have $\ttm_{A,\la}=\pa h\la\in\Knr'$.
Now we assume that $\deg(A)\geq 1$ and let $i$ be the biggest $i$ such that $\la_i< \sg_i(A)$.
We write
$$
\eap=\frak m_1\cdot\frak m_2 \ \text{  and  }  \ \faf=\frak n_2\cdot\frak n_1,
$$ where
$\frak m_1=M_{n-1}(A^+)M_{n-2}(A^+)\cdots M_{i}(A^+)$,
$\frak m_2=M_{i-1}(A^+)M_{i-2}(A^+)\cdots M_{1}(A^+)$,
$\frak n_1=M_{i}'(A^-)M_{i+1}'(A^-)\cdots M_{n-1}'(A^-)$,
$\frak n_2=M_1'(A^-)M_{2}'(A^-)\cdots M_{i-1}'(A^-)$.
Let $C=(a_{k,l}^0\mid a_{k,l}^1)_{i\leq k,l\leq n}$ be the submatrix of $A$ at the bottom right corner. Then we have
$
\ttm_{A,\la}=\frak n_2 \fcf \pa h\la \bar h_{A_1^0}
\ecp  \frak m_2.
$
Hence by Lemma  \ref{eap hla}
we have in $\Knr$
$$\ttm_{A,\la}= \frak n_2 \bpa h{\la'}(\fcf \bar h_{A_1^0}
\ecp) \frak m_2,$$
where $\la'=\la+\ro(C^-)-\co(C^-)$.
Furthermore by Lemma \ref{monomial}(2), we have in $\Knr$
$$
\fcf \bar h_{A_1^0} \ecp = \pm \ecp \bar h_{A_1^0} \fcf + \frak f
$$
where  $\frak f \in \mathcal W_{k-1}$ and $k=\deg (C^+) +\deg (C^-) + a_{1,1}^1+\ldots +a_{n,n}^1 $.
Thus we have in $\Knr$
\begin{equation}\label{mAla}
\ttm_{A,\la}=\pm \frak n_2 \bpa h {\la'} \ecp \bar h_{A_1^0} \fcf \frak m_2 +  \frak n_2 \bpa h{\la'}\frak f \frak m_2.
\end{equation}
By Lemma \ref{monomial}(1) we have $\frak n_2 \pa h{\la'}\frak f \frak m_2 \in \mathcal W_{\deg(A)-1}$ since $\deg(\frak n_2)+k+\deg(\frak m_2)= \deg (A)$. Hence by the induction hypothesis we have
\begin{equation}\label{n2 hla' fm2}
\frak n_2 \bpa h{\la'}\frak f \frak m_2\in \Knr'.
\end{equation}
By
Lemma \ref{eap hla} we have in $\Knr$  $$\bpa h{\la'}\ecp=\ecp \bpa h {\la''},$$ where $\la''=\la'-\ro(C^+)+\co(C^+)=\la+\ro(C^-)-\co(C^-)-\ro(C^+)+\co(C^+)$.
If $\la_i''<0$ then we have $\pa h{\la''}=0$, and hence
$\frak n_2 \pa h {\la'} \ecp \bar h_{A_1^0} \fcf \frak m_2=\frak n_2 \ecp \pa h {\la''} \bar h_{A_1^0} \fcf \frak m_2=0$.
 Therefore
by \eqref{mAla} and \eqref{n2 hla' fm2} we have $\ttm_{A,\la}=
\frak n_2 \pa h{\la'}\frak f \frak m_2\in\Knr'$. If $\la_i''\geq 0$,
then  we have $\la''_i=0$ and $a_{i,i}^1=1$, since $\la''_i=\la_i-\sigma_i(A)+a_{i,i}^1<a_{i,i}^1\leq 1$.
This implies that $\pa h {\la''} h_{\bar i} =0$. Therefore we have $\frak n_2 \pa h {\la'} \ecp \bar h_{A_1^0} \fcf \frak m_2=\frak n_2 \ecp \pa h {\la''} \bar h_{A_1^0} \fcf \frak m_2=0$.
Consequently, by \eqref{mAla} and \eqref{n2 hla' fm2} we have $\ttm_{A,\la}=
\frak n_2 \pa h{\la'}\frak f \frak m_2\in\Knr'$.
The proof is completed.
\end{proof}

\subsection{ Isomorphism with $\Qrz$}
By restricting the map $\phr$ defined in \eqref{def of phir} to $\Unz$, we obtain a surjective superalgebra homomorphism
\begin{equation}\label{phrz}
\phrz:\Unz\ra\Qrz.
\end{equation}
By \cite[Prop. 4.2 \& 4.3]{DW15}, we have the following result.

\begin{Lem}\label{kerphirz}
  For $\la \in \Lanr$, $1\leq i \leq n$ and $t\in \mbn$, we have
  \begin{itemize}
    \item [(1)] $1-\sum_{\nu \in \Lanr}\pa h \nu \in \ker (\phrz) $;
    \item [(2)] $\pa {h_i} t \pa h \la -\pa {\la_i} t \pa h \la \in \ker (\phrz) $;
    \item [(3)] $\pa h \la h_{\bar i} \in \ker (\phrz) $ if $\la_i=0$.
  \end{itemize}
\end{Lem}
By Lemma \ref{kerphirz},  we have $\phrz(I_r)=0$. Hence
 $\phrz$ induces a surjective superalgebra homomorphism
$
\phrz':\Knr= {\Unz}/I_r\ra\Qrz.
$
The following result is the super analogue of \cite[Th. 4.12]{FG}.
\begin{Thm}\label{ker1}
The map $\phrz'$ is a superalgebra isomorphism. In particular the kernel of $\phrz$
is generated by the elements $1-\sum_{\nu\in\Lanr}\pa h \nu$, $\pa {h_i}{t}\pa h\la -\pa {\la_i}{t}\pa h\la$,
$h_{\bar{i}}\pa h\mu$
for $t \in \mbn$, $1\leq i\leq n$ and $\la,\mu \in \Lanr$ with $\mu_i=0$.
\end{Thm}
\begin{proof}
By Proposition \ref{basisforQrz}, the set $\phrz'(\frak M_r)$ forms a $\mbz$-basis for ${\Qrz}$. This together with Proposition \ref{reduction}  implies that the set $\frak M_r$ forms a $\mbz$-basis of $\Knr$ and hence $\phrz'$ is a superalgebra isomorphism.
\end{proof}

\subsection{ Isomorphism via the modified form}
The superalgebra homomorphism $\phr:\Un \rightarrow \Qr$ induces a surjective superalgebra homomorphism
$
\dphr: \dUn \rightarrow \Qr
$
such that
$$\dphr(\pi_{\la,\mu}(u))=
\begin{cases}\pa h \la \phr(u) \pa h \mu &\text{if $\la,\mu\in\Lanr$}\\
0&\text{otherwise}.
\end{cases}
$$
for $u\in \Un$ and $\la, \mu \in \mbzn$.
By restricting the map $\dphr$ to $\dUnz$, we obtain a surjective superalgebra homomorphism
\begin{equation}\label{dphrz}
\dphrz:\dUnz\ra\Qrz.
\end{equation}

Let $\dot I_r$ be the two sided ideal of $\dUnz$ generated by the elements $ 1_\la$ and $ h_{\bar i}1_\mu $ for $1\leq i \leq n$, $\la \notin \Lanr$ and $\mu \in \Lanr $ with $\mu_i=0$. By Lemma \ref{kerphirz}, we have
$\dphrz(\dot I_r)=0$. Hence
the map $\dphrz$ induces a surjective superalgebra homomorphism
  $$
  \dphrz':\dUnz/\dot I_r \rightarrow \Qrz.
  $$
For notational simplicity, we will denote, by abuse of notation, the images of $e_j^{(m)}   1_\la$, $f_j^{(m)}  1 _\la$, in $\dUnz/\dot I_r$ by the same letters.

\begin{Lem}\label{vir}
There is a surjective superalgebra homomorphism
$$\vi_r:\Unz\ra\dUnz/\dot I_r$$ such that
$\vi_r(u)=\sum_{\la\in\mbzn}u1_\la=\sum_{\la\in\Lanr}u1_\la$ for $u\in\Unz$.
\end{Lem}
\begin{proof}
Clearly there is a linear map $\vi_r:\Unz\ra\dUnz/\dot I_r$ such that
$\vi_r(u)=\sum_{\la\in\mbzn}u1_\la=\sum_{\la\in\Lanr}u1_\la$ for $u\in\Unz$.
Let $x\in\Unz\cap\U_{\nu'}$ and $y\in\Unz\cap\U_{\nu''}$, where $\nu',\nu''\in\mbz\Pi(n)$. Then we have
\begin{equation*}
\begin{split}
\vi_r(x)\vi_r(y)&=\sum_{\la\in\mbzn}x1_\la\sum_{\mu\in\mbzn}y1_\mu
 =\sum_{\la,\mu\in\mbzn}\pi_{\la+\nu',\la-\nu''}(xy)\pi_{\mu,\mu}(1)\\
&=\sum_{\mu\in\mbzn}\pi_{\mu+\nu'+\nu'',\mu}(xy)=\vi_r(xy).
\end{split}
\end{equation*}
Therefore $\vi_r$ is an algebra homomorphism.
Furthermore if $\la\in\Lanr$ then we have
\begin{equation}\label{vir(bpa h la)}
 \vi_r\bigg(\bpa h\la\bigg)
=\sum_{\mu\in\Lanr\atop\mu\geq\la}\bpa\mu\la {1_\mu}=1_\la.
\end{equation}
It follows that
$\vi_r(e_j^{(m)}\pa h\la)=e_j^{(m)}   1_\la$,
$\vi_r(e_{\bar j}\pa h\la)=e_{\bar j}  1_\la$,
$\vi_r(f_j^{(m)} \pa h\la)=f_j^{(m)}  1 _\la$,
 $\vi_r(f_{\bar j} \pa h\la)=f_{\bar j}  1_\la$ and
 $\vi_r(h_{\bar i} \pa h\la)=h_{\bar i}  1_\la$ for $1 \leqslant i \leqslant n, 1 \leqslant j \leqslant n-1$, $m \in \mathbb{N}$ and $\la\in\Lanr$.
Thus, $\vi_r$ is surjective. The proof is completed.
\end{proof}

We are now ready to prove that $\dUnz/\dot I_r$ is isomorphic to $\Qrz$.
\begin{Thm}\label{ker2}
The map $\dphrz'$ is a superalgebra isomorphism. In particular, the kernel of $\dphrz$ is
generated by the elements $ 1_\la$ and $ h_{\bar i}1_\mu $ for $1\leq i \leq n$, $\la \notin \Lanr$ and $\mu \in \Lanr $ with $\mu_i=0$.
\end{Thm}
\begin{proof}
By \eqref{vir(bpa h la)} we have $\vi_r(I_r)=0$. Hence the map $\vi_r$ induces a surjective superalgebra homomorphism
  $
  \vi_r':\Knr=\Unz/{I_r} \rightarrow \dUnz/\dot I_r.
  $
Clearly we have $\phrz'=\dphrz'\circ \vi_{r}'$.
Hence by Theorem \ref{ker1}, we conclude that $\dphrz'$ is injective. Therefore, $\dphrz'$ is a superalgebra isomorphism. The proof is completed.
\end{proof}

\subsection{Presentation over a commutative ring $\mpK$}
Recall that $\mpK$ is a commutative ring with identity $1$.
Let $\Qrk=\Qrz\ot_\mbz\mpK.$
The  map $\phrz$ defined in \eqref{phrz}
induces a surjective superalgebra homomorphism
 $\phrk:=\phrz\ot id: \Unk\ra\Qrk. $
By Proposition \ref{F} and Theorem \ref{ker1} we obtain the following result.
\begin{Thm}\label{ker of phrk}
 The kernel of $\phrk$ is generated by the elements $1-\sum_{\nu\in\Lanr}\pa h \nu$, $\pa {h_i}{t}\pa h\la -\pa {\la_i}{t}\pa h\la$,
$h_{\bar{i}}\pa h\mu$
for $t \in \mbn$, $1\leq i\leq n$ and $\la,\mu \in \Lanr$ with $\mu_i=0$.
Therefore the queer Schur superalgebra $\Qrk$ is generated
by the even generators
$x_{i,j}^{(m)}$, $\pa {h_i+c} t$ and the odd generators $\bar x_{i,j}$, $h_{\bar i}$ ($1\leq i \neq j \leq n$, $c \in \mbz$, $m, t \in \mbn$)
 subject to the
relations (a1)-(a3), (b1)-(b3), (c1)-(c3), (d1)-(d7) together with the following extra relations:
\begin{itemize}
\item[(f1)]
$1=\sum_{\nu\in\Lanr}\pa h \nu$,
\item[(f2)]
$\pa {h_i}{t}\pa h\la=\pa {\la_i}{t}\pa h\la$, for $t \in \mbn$, $1\leq i\leq n$ and $\la \in \Lanr$.
\item[(f3)]
$h_{\bar{i}}\pa h\mu=0$
for  $1\leq i\leq n$ and $\mu \in \Lanr$ with $\mu_i=0$.
\end{itemize}
\end{Thm}

The  map $\dphrz$ defined in \eqref{dphrz}
induces a surjective superalgebra homomorphism
 $\dphrk:=\dphrz\ot id: \dUnk\ra\Qrk.$
By Theorem \ref{ker2} and Lemma \ref{dUnk}  we obtain the following result.
\begin{Thm}\label{ker of dphrk}
 The kernel of $\dphrk$ is
generated by the elements $ 1_\la$ and $ h_{\bar i}1_\mu $ for $1\leq i \leq n$, $\la \notin \Lanr$ and $\mu \in \Lanr $ with $\mu_i=0$. In particular, the
queer Schur superalgebra $\Qrk$
is generated
by the even generators
$x_{i,j}^{(m)}$, $1_\la$ and the odd generators $\bar x_{i,j}$, $h_{\bar i}$ ($1\leq i \neq j \leq n$,  $m\in \mbn$, $\la\in\mbzn$) subject to the relations (a1)-(a3), (b1)-(b3), (d5)-(d7) together with the following relations:
\begin{itemize}
\item[(g1)]
$1_\la=0$ for $\la\not\in\Lanr$,\quad $\sum_{\nu\in\Lanr}1_\nu=1$,\quad $1_\la 1_\mu=\dt_{\la,\mu}1_\la$ for $\la,\mu\in\mbzn;$ \\
$h_{\bar i}1_\la=1_\la h_{\bar i}$ for $\la\in\mbzn$ and $1\leq i\leq n;$\\
 $h_{\bar i}1_\mu=0 $  for $\mu\in \Lanr $ with $\mu_i=0;$\\
 $h_{\bar i}^2=\sum_{\la\in\Lanr}\la_i 1_\la$,\quad $h_{\bar i}h_{\bar j}=-h_{\bar j}h_{\bar i}$ for $i\not=j;$
\item[(g2)]
$
x_{i,i+1}^{(m)} x_{j+1,j}^{(s)}=x_{j+1,j}^{(s)} x_{i,i+1}^{(m)}+\dt_{i,j} \sum\limits_{\la\in\Lanr\atop 1\leq t\leq\min (m,s)}x_{i+1,i}^{(s-t)}\bpa{\la_i-\la_{i+1}-m-s+2t}{t} 1_\la x_{i,i+1}^{(m-t)}
;$
\item[(g3)]
$\bar x_{i,i+1} \bar x_{j+1,j}=-\bar x_{j+1,j} \bar x_{i,i+1}+\dt_{i,j}\sum\limits_{\la\in\Lanr}(\la_i+\la_{i+1})1_\la;$
\item[(g4)]
$ x_{i,i+1}^{(m)} 1_\la = \begin{cases}
    1_{\la+m\al_{i}}x_{i,i+1}^{(m)} &{\text{if $\la+m\al_{i}\in\La(n,r)$},} \\
0 &{\text{otherwise}},
\end{cases} $\\
$1_\la x_{i,i+1}^{(m)} =  \begin{cases}
x_{i,i+1}^{(m)}1_{\la-m\al_{i}} &{\text{if $\la-m\al_{i}\in\La(n,r)$},}\\
 0&{\text{otherwise}},
\end{cases}$\\
$x_{i+1,i}^{(m)}1_\la  =
\begin{cases}
1_{\la-m\al_i}  x_{i+1,i}^{(m)} &{\text{if $\la-m\al_{i}\in\La(n,r)$},}\\
 0&{\text{otherwise}},
\end{cases}$\\
$1_\la x_{i+1,i}^{(m)}  =
\begin{cases}
 x_{i+1,i}^{(m)}1_{\la+m\al_i}  &{\text{if $\la+m\al_{i}\in\La(n,r)$},}\\
 0&{\text{otherwise}};
\end{cases}$
\item[(g5)]
$
\bar x_{i,i+1}1_\la =\begin{cases}1_{\la+\al_i} \bar x_{i,i+1},
 &{\text{if $\la+\al_{i}\in\La(n,r)$},}\\
  0&{\text{otherwise}},
\end{cases}$\\
$1_\la\bar x_{i,i+1} =\begin{cases} \bar x_{i,i+1}1_{\la-\al_i},
 &{\text{if $\la-\al_{i}\in\La(n,r)$},}\\
  0&{\text{otherwise}},
\end{cases}$
\\
$\bar x_{i+1,i}1_{\la}
=\begin{cases} 1_{\la-\al_i} \bar x_{i+1,i},
 &{\text{if $\la-\al_{i}\in\La(n,r)$},}\\
  0&{\text{otherwise}},
\end{cases}
$\\
$1_{\la}\bar x_{i+1,i}
=\begin{cases} \bar x_{i+1,i}1_{\la+\al_i} ,
 &{\text{if $\la+\al_{i}\in\La(n,r)$},}\\
  0&{\text{otherwise}}.
\end{cases}
$
\end{itemize}
\end{Thm}

\subsection{Frobenius morphism for queer Schur superalgebras}
 Using Proposition \ref{Frobenius morphism} and Theorem \ref{ker of phrk} we can construct the Frobenius morphism $\sfF_r$ between queer Schur superalgebras as follows.

\begin{Thm}\label{Frobenius morphism for queer Schur algebras}
There is a natural $\Fp$-algebra homomorphism
$\sfF_r:\QprFp\ra\QrFp$
such that
$$\sfF_r(x_{i,j}^{(m)})=
\begin{cases}
x_{i,j}^{(m/p)}&\text{if $p|m$}\\
0&\text{otherwise,}
\end{cases}
\sfF_r\big(\bpa{h}\la\big)=
\begin{cases}
\bpa{h}{p^{-1}\la} &\text{if $p|\la_i$, $\forall i$}\\
0&\text{otherwise,}
\end{cases}
$$
and $\sfF_r(\bar x_{i,j})=0$, $\sfF_r(h_{\bar i})=0$ for $1\leq i \neq j \leq n$, $m \in \mbn$ and $\la\in\La(n,pr)$.
\end{Thm}

\section{The quantum superalgebra $\Unq$ and $\Qrq$}
\subsection{ Definition of $\Unq$}
Let $\Unq$ be the quantum enveloping superalgebra of $\qn$ over $\mbq(v)$ defined in \cite{Olshanski},
where $\q$ is an indeterminate. By \cite[Th. 2.1]{GJKK}, we have the following presentation of $\Unq$.

\begin{Prop}\label{quantum superalgebra}
  The quantum superalgebra $\Unq$ is isomorphic to the unital associative superalgebra over $\mbq(\q)$ generated by even generators $K_i^{\pm 1}, E_j, F_j$ and odd generators $K_{\bar i}, E_{\bar j}, F_{\bar j}$, for $ 1 \leq i \leq n, 1 \leq j \leq {n-1} $, satisfying the following relations:\\
(QQ1)
$$
\begin{aligned}
K_i K_i^{-1}=1 & =K_i^{-1} K_i, \quad K_i K_j=K_j K_i, \quad K_i K_{\bar{j}}=K_{\bar{j}} K_i, \\
K_{\bar{i}} K_{\bar{j}}+K_{\bar{j}} K_{\bar{i}} & =2 \delta_{i j} \frac{K_i^2-K_i^{-2}}{\q^2-\q^{-2}};
\end{aligned}
$$
(QQ2)
$$
\begin{array}{ll}
K_i E_j=\q^{\delta_{i,j}-\delta_{i,j+1}} E_j K_i, & K_i E_{\bar{j}}=\q^{\delta_{i,j}-\delta_{i,j+1}} E_{\bar{j}} K_i, \\
K_i F_j=\q^{-(\delta_{i,j}-\delta_{i,j+1})} F_j K_i, & K_i F_{\bar{j}}=\q^{-(\delta_{i,j}-\delta_{i,j+1})} F_{\bar{j}} K_i ;
\end{array}
$$
(QQ3)
$$
\begin{aligned}
& K_{\bar{i}} E_i-\q E_i K_{\bar{i}}=E_{\bar{i}} K_i^{-1}, \quad \q K_{\bar{i}} E_{i-1}-E_{i-1} K_{\bar{i}}=-K_i^{-1} E_{\overline{i-1}}, \\
& K_{\bar{i}} F_i-\q F_i K_{\bar{i}}=-F_{\bar{i}} K_i, \quad \q K_{\bar{i}} F_{i-1}-F_{i-1} K_{\bar{i}}=K_i F_{\overline{i-1}}, \\
& K_{\bar{i}} E_{\bar{i}}+\q E_{\bar{i}} K_{\bar{i}}=E_i K_i^{-1}, \quad \q K_{\bar{i}} E_{\overline{i-1}}+E_{\overline{i-1}} K_{\bar{i}}=K_i^{-1} E_{i-1}, \\
& K_{\bar{i}} F_{\bar{i}}+\q F_{\bar{i}} K_{\bar{i}}=F_i K_i, \quad \q K_{\bar{i}} F_{\overline{i-1}}+F_{\overline{i-1}} K_{\bar{i}}=K_i F_{i-1}, \\
& K_{\bar{i}} E_j-E_j K_{\bar{i}}=K_{\bar{i}} F_j-F_j K_{\bar{i}}=K_{\bar{i}} E_{\bar{j}}+E_{\bar{j}} K_{\bar{i}}=K_{\bar{i}} F_{\bar{j}}+F_{\bar{j}} K_{\bar{i}}=0 \quad \text { for } j \neq i, i-1;
\end{aligned}
$$
(QQ4)
$$
\begin{aligned}
& E_i F_j-F_j E_i=\delta_{i j} \frac{K_i K_{i+1}^{-1}-K_i^{-1} K_{i+1}}{\q-\q^{-1}}, \\
& E_{\bar{i}} F_{\bar{j}}+F_{\bar{j}} E_{\bar{i}}=\delta_{i j}\left(\frac{K_i K_{i+1}-K_i^{-1} K_{i+1}^{-1}}{\q-\q^{-1}}+\left(\q-\q^{-1}\right) K_{\bar{i}} K_{\overline{i+1}}\right), \\
& E_i F_{\bar{j}}-F_{\bar{j}} E_i=\delta_{i j}\left(K_{i+1}^{-1} K_{\bar{i}}-K_{\overline{i+1}} K_i^{-1}\right), \\
& E_{\bar{i}} F_j-F_j E_{\bar{i}}=\delta_{i j}\left(K_{i+1} K_{\bar{i}}-K_{\overline{i+1}} K_i\right) ;
\end{aligned}
$$
(QQ5)
$$
\begin{aligned}
& E_{\bar{i}}^2= {-}\frac{\q-\q^{-1}}{\q+\q^{-1}} E_i^2, \quad F_{\bar{i}}^2=\frac{\q-\q^{-1}}{\q+\q^{-1}} F_i^2, \\
& E_i E_{\bar{j}}-E_{\bar{j}} E_i=F_i F_{\bar{j}}-F_{\bar{j}} F_i=0 \quad \text { for }|i-j| \neq 1, \\
& E_i E_j-E_j E_i=F_i F_j-F_j F_i=E_{\bar{i}} E_{\bar{j}}+E_{\bar{j}} E_{\bar{i}}=F_{\bar{i}} F_{\bar{j}}+F_{\bar{j}} F_{\bar{i}}=0 \text { for }|i-j|>1,\\
& E_i E_{i+1}-\q E_{i+1} E_i=E_{\bar{i}} E_{\overline{i+1}}+\q E_{\overline{i+1}} E_{\bar{i}}, \quad E_i E_{\overline{i+1}}-\q E_{\overline{i+1}} E_i=E_{\bar{i}} E_{i+1}-\q E_{i+1} E_{\bar{i}}, \\
& \q F_{i+1} F_i-F_i F_{i+1}=\q F_{\overline{i+1}} F_{\bar{i}}+F_{\bar{i}} F_{\overline{i+1}}, \quad \q F_{\overline{i+1}} F_i-F_i F_{\overline{i+1}}=\q F_{i+1} F_{\bar{i}}-F_{\bar{i}} F_{i+1};
\end{aligned}
$$
(QQ6)
$$
\begin{aligned}
& E_i^2 E_j-\left(\q+\q^{-1}\right) E_i E_j E_i+E_j E_i^2=0, \quad F_i^2 F_j-\left(\q+\q^{-1}\right) F_i F_j F_i+F_j F_i^2=0, \\
& E_i^2 E_{\bar{j}}-\left(\q+\q^{-1}\right) E_i E_{\bar{j}} E_i+E_{\bar{j}} E_i^2=0, \quad F_i^2 F_{\bar{j}}-\left(\q+\q^{-1}\right) F_i F_{\bar{j}} F_i+F_{\bar{j}} F_i^2=0,
\end{aligned}
$$
where $|i-j|=1$.
\end{Prop}

For $m \geq 1$, let
$$
[m]^!=[m][m-1] \cdots[1] \quad \text { where }[m]=\frac{\q^m-\q^{-m}}{\q-\q^{-1}} .
$$
We also use the convention $[0]={0,\ }[0]^!=1$. For $c \in \mathbb{Z}, {m} \geq 1$, set
$$
\bigg[{c \atop m}\bigg]=\frac{[c][c-1] \cdots[c-m+1]}{[m]^!}, \quad \bigg[{c \atop 0}\bigg]=1 .
$$
For $Z\in {\Unq}$ let
 $Z^{(m)}=\frac{Z^m}{[m]^!}.$

Let $\sZ=\mbz[\q, \q^{-1}]$. Define $\Unzq$ be the $\sZ$-subsuperalgebra of $\Unq$ generated by
$$
K_i^{\pm 1},\  \bigg[{K_i;0\atop t}\bigg],\  E_j^{(m)},\  F_j^{(m)},\ K_{\bar i},\  E_{\bar j},\  F_{\bar j}\  (1 \leq i \leq n, \ 1\leq j\leq n-1,\ t,m \in \mbn),
$$
where $\big[{K_i;c\atop t}\big]=\prod_{s=1}^{t}\frac{K_i \q^{c-s+1}-K^{-1}_i \q^{-c+s-1}}{\q^s-\q^{-s}}$ for $t\in \mbn, c \in \mbz$.

\subsection{Integral form of $\Unq$}
For $1 \leq i \neq j \leq n$, we introduce inductively the root vectors $X_{i,j}$ and $\bar X_{i,j}$ as follows (see \cite{DW15}). For $1 \leq i \leq n-1$, we set
$$
X_{i, i+1}=E_i, \quad X_{i+1, i}=F_i, \quad \bar{X}_{i, i+1}=E_{\bar{i}}, \quad \bar{X}_{i+1, i}=F_{\bar{i}} .
$$
For $|j-i|>1$, we define
\begin{equation}\label{Xij}
  \begin{split}
     X_{i, j}:= & \begin{cases}X_{i, k} X_{k, j}-\q X_{k, j} X_{i, k} & \text { if } i<j, \\ X_{i, k} X_{k, j}-\q^{-1} X_{k, j} X_{i, k} & \text { if } i>j;\end{cases} \\
      \bar{X}_{i, j}:= &  \begin{cases}X_{i, k} \bar{X}_{k, j}-\q \bar{X}_{k, j} X_{i, k} & \text { if } i<j, \\ \bar{X}_{i, k} X_{k, j}-\q^{-1} X_{k, j} \bar{X}_{i, k} & \text { if } i>j;\end{cases}
  \end{split}
\end{equation}
where $k$ is strictly between $i$ and $j$. Note that $X_{i, j}, \bar{X}_{i, j}$ are independent of the choice of $k$. By definition  $X_{i, j}$ are even elements and $\bar{X}_{i, j}$ are odd elements.

For $A=\left(A_0, A_1\right) \in \Mn$  let
\begin{equation}\label{EapFaf}
\begin{split}
  \Eap&=\prod_{1 \leq i<j \leq n}\big(X_{i, j}^{(a_{i j}^0)} \bar{X}_{i, j}^{a_{i j}^1}\big)=M_{n-1}(A^+)M_{n-2}(A^+)\cdots  M_{1}(A^+),\\
  \Faf&=\prod_{1 \leq i<j \leq n}\big(X_{j, i}^{(a_{j i}^0)} \bar{X}_{j, i}^{a_{j i}^1}\big)=M_1'(A^-)M_{2}'(A^-)\cdots  M_{n-1}'(A^-),
\end{split}
\end{equation}
where $A_0=(a_{i j}^0), A_1=(a_{i j}^1)$, and
$$
\begin{gathered}
M_j(A^+)=\big(X_{j, j+1}^{ (a_{j, j+1}^0 )} \bar{X}_{j, j+1}^{a_{j, j+1}^1}\big) \cdots\big(X_{j, n}^{ (a_{j, n}^0 )} \bar{X}_{j, n}^{ {a^1_{j,n}}}\big),\\
M_j'(A^-)=\big(X_{n, j}^{ (a_{n, j}^0 )} \bar{X}_{n, j}^{a_{n, j}^1}\big) \cdots\big(X_{j+1, j}^{ (a_{j+1, j}^0 )} \bar{X}_{j+1, j}^{a_{j+1, j}^1}\big).
\end{gathered}
$$
For $\la=(\la_1,\la_2,\ldots, \la_n) \in \mbnn$, let
\begin{equation*}\label{Kla}
  \Kla = \prod_{i=1}^{n} \gp {K_i;0} {\la_i}.
\end{equation*}
For $D=(D_1,D_2,\ldots, D_n) \in \mbz_2^n$, let
\begin{equation*}\label{barKD}
  \bar K_D  = \prod_{i=1}^{n} K_{\bar i}^{D_i}.
\end{equation*}
The following result was given in \cite[Prop. 8.2]{DW15}.
\begin{Prop}\label{basis of Unzq}
By \cite[Prop. 8.2]{DW15}, the set
\begin{equation*}
   {\Bigg\{}\ttu^\q_{A,\dt}:=\Faf  \prod_{i=1}^{n}K_i^{\dt_i} \gp K {A_0^0}\bar{K}_{A_1^0}\Eap \mid A \in \Mn , \dt\in \mbzn_2  {\Bigg\}}
\end{equation*}
forms a $\sZ$-basis for $\Unzq$.
\end{Prop}
\subsection{The modified quantum superalgebra $\dUnq$}
Recall $\Pi(n)=\left\{\alpha_j \mid 1\leq j \leq n-1\right\}$. We have the following direct sum decomposition:
$$
\Unq=\bigoplus_{\nu \in \mbz \Pi(n)} \Uq_{\msQ,\nu},
$$
where $\Uq_{\msQ,\nu}$ is defined by the conditions $\Uq_{\msQ,\nu'} \Uq_{\msQ,\nu''} \subseteq \Uq_{\msQ,\nu'+\nu''}$, $K_i^{\pm 1}, K_{\bar{i}} \in \Uq_{\msQ,0}$, $E_j, E_{\bar{j}} \in \Uq_{\msQ,\alpha_j}$, $F_j, F_{\bar{j}} \in \Uq_{\msQ,-\alpha_j}$ for all $\nu', \nu'' \in \mbz \Pi(n)$, $1\leq i \leq n$ and $1 \leq j \leq n-1$.

Following \cite{Lubk}, we introduce the modified form of $\Unq$ as follows.
Let
$$
\dUnq=\bigoplus_{\la, \mu \in \mbzn}\ \Unq/(\sum_{\bfj \in \mbzn}(K^\bfj -\q^{\la\cdot\bfj})\Unq+\sum_{\bfj \in \mbzn}\Unq(K^\bfj -\q^{\mu\cdot\bfj})),
$$
where $K^\bfj =\prod_{1\leq i\leq n}K_i^{j_i}, \la\cdot\bfj=\sum_{1\leq i\leq n}\la_i {j_i}$. Let
$$
\pi_{\la, \mu}:\Unq \rightarrow\Unq/(\sum_{\bfj \in \mbzn}(K^\bfj -\q^{\la\cdot\bfj})\Unq+\sum_{\bfj \in \mbzn}\Unq(K^\bfj -\q^{\mu\cdot\bfj}))
$$
 be the canonical projection.
We define the product in $\dUnq$ as follows. For $\la', \mu', \la'', \mu'' \in \mbzn$ with $\la'-\mu', \la''-\mu'' \in \mbz \Pi(n)$ and any $t \in \Uq_{\msQ,\la'-\mu'}, s \in \Uq_{\msQ,\la''-\mu''}$, define
$$
\pi_{\la', \mu'}(t) \pi_{\la'', \mu''}(s)= \begin{cases}\pi_{\la', \mu''}(ts), & \text { if } \mu'=\la'', \\ 0 & \text { otherwise. }\end{cases}
$$
Then $\dUnq$ becomes an associative superalgebra with the above product. Moreover, the algebra $\dUnq$ is naturally a $\Unq$-bimodule defined by $t' \pi_{\la', \la''}(s) t''=\pi_{\la'+\nu', \la''-\nu''}\left(t' s t''\right)$ for $t' \in$ $\Uq_{\msQ,\nu'}, s \in \Unq, t^{\prime \prime} \in \Uq_{\msQ,\nu''}$ and $\la', \la'' \in \mbzn$.

Let $\dUnzq$ be the $\sZ$-subalgebra of $\dUnq$ generated by the elements $E_j^{(m)}  1_\la$, $E_{\bar j}  1_\la$, $F_j^{(m)}  1 _\la$, $F_{\bar j}  1_\la$ and $K_{\bar i}   1_\la$ for $1 \leqslant i \leqslant n, 1 \leqslant j \leqslant n-1$ and $m \in \mbn$, where $ 1_\la=\pi_{\la, \la}(1)$.

\subsection{The quantum queer Schur superalgebra $\Qrq$}
Let $V_\q$ be the vector superspace over $\mbq(\q)$ with dimension vector $\bfdim(V_\q)=(n|n)$.
By \cite{Olshanski} there is  a representation $(\Phi_r, V_\q^{\otimes r})$ of $\Unq$,
which can be viewed as a deformation of the representation
$(\phr, V^{\ot r})$ of $\Un$.
Thus we obtain a  superalgebra homomorphism:
\begin{equation}\label{def of Phir}
\Phi_r: \Unq \rightarrow \End_{\mbq(\q)} (V_\q^{\otimes r}).
\end{equation}
The algebra
$$
\Qrq:=\Phi_r(\Unq)
$$
is called the quantum queer Schur superalgebra.

The Hecke-Clifford algebra $\HC$ is the associative superalgebra over $\mbq(\q)$ with even generators $T_1, \cdots , T_{r-1}$ and odd generators $c_1, \cdots , c_r$ subject to \eqref{Clifford} and the following relations:
$$
\begin{aligned}
& \left(T_i-\q\right)\left(T_i+\q^{-1}\right)=0, \quad T_i c_j=c_j T_i \quad(j \neq i, i+1), \\
& T_i T_{i^{\prime}}=T_{i^{\prime}} T_i \quad\left(\left|i-i^{\prime}\right|>1\right), \quad T_i c_i=c_{i+1} T_i, \\
& T_i T_{i+1} T_i=T_{i+1} T_i T_{i+1}, \quad T_i c_{i+1}=c_i T_i-\left(\q-\q^{-1}\right)\left(c_i-c_{i+1}\right),
\end{aligned}
$$
for all $1 \leq i,i' \leq r - 1$ and $1\leq j \leq r$.
There exists a representation $(\Psi_r, V_\q^{\ot r})$ of the Hecke--Clifford algebra
$\HC$ defined in \cite{Olshanski}. It was proved in [loc. cit.] that
$\Qrq=\End_{\HC}(V_\q^{\otimes r})$.
The following result was given in \cite[Th. 9.2]{DW15}.
\begin{Thm}
The kernel of  the map $\Phi_r: \Unq \rightarrow \Qrq$ is the two sided ideal of $\Unq$ generated by
$K_1 \cdots K_n-\q^r$, $(K_i-1 ) (K_i-\q ) \cdots (K_i-\q^r )$ and $K_{\bar{i}} (K_i-\q ) \cdots (K_i-\q^r )$ for $1\leq i\leq n$.
\end{Thm}

For $r\in\mbn$ let   $\Qrzq=\Phi_r(\Unzq).$
By abuse of notation,  we shall denote the images of  $\sgp {K_i;0} t$, $K_{\bar i}$, $\Eap$, $\Faf$, etc. in $\Qrzq$ by the same letters.
The following result was given in \cite[Cor. 9.3]{DW15}.
\begin{Prop}\label{basisforUnrzq}
  The set
  $
  \big\{ \Faf \gp K {\bfsg(A)} \bar{K}_{A_1^0} \Eap \mid A \in \Mnr \big\}
  $
  forms a $\sZ$-basis for $\Qrzq$.
\end{Prop}

\section{The superalgebras $\Unkq$ and $\dUnkq$}
\subsection{Presentation of $\Unkq$}

Let $\mpK$ be a commutative ring containing an invertible element $\ep$. We regard $\mpK$ as a  $\sZ$-module by specializing
$\q$ to $\ep$.
For $c\in\mbz$ and $t\in\mbn$ we shall denote the image  of
$\big[{c\atop t}\big]$ in $\mpK$ by $\big[{c\atop t}\big]_\ep$.
Let $$\Unkq=\Unzq\ot_\sZ\mpK.$$
For $x\in\Unzq$  we  shall denote  its image in $\Unkq$  by the same letter.
 {As in the classical formulas, a divided power of negative index means zero.}
Let $\Unkpq$ (resp. $\Unkmq$) be the $\mpK$-subalgebra of $\Unkq$ generated by
 $E_j^{(k)}$, $E_{\bar{j}}$, (resp. $F_j^{(k)}$, $F_{\bar{j}}$)  for  $1\leq j \leq n-1$ and $k\in \mbn$. Furthermore let
  $\Unkzq$ be the $\mpK$-subalgebra of $\Unkq$ generated by
$K_i^{\pm 1}$, $\sgpv {K_i;0} t$, $K_{\bar{i}}$  for $1\leq i \leq n$ and $t\in \mbn$.

The following result can be proved in a way similar to the proof of Lemma \ref{F+} by using the commutation formulas for higher order quantum root vectors given in \cite[\S7]{DW15}.

\begin{Lem}
$(1)$
The superalgebra $\Unkpq$ is the $\mpK$-superalgebra generated by the even generators
$X_{i,j}^{(m)}$ and the odd generators
$\bar X_{i,j}$ $(1\leq i<j\leq n, m \in \mbn)$ subject to the relations (qa1)-(qa3)  below:
\begin{itemize}
\item[(qa1)]
$X_{i,j}^{(m)}X_{i,j}^{(s)}=\sgpv{m+s}{ m}X_{i,j}^{(m+s)},\quad
X_{i,j}^{(0)}=1,$\\
$X_{i,j}^{(m)} X_{k,l}^{(s)}=X_{k,l}^{(s)} X_{i,j}^{(m)}$ if $i<j<k<l$ or $i<k<l<j,$\\
$X_{i,j}^{(m)} X_{k,l}^{(s)}=\bfv^{-m s} X_{k,l}^{(s)} X_{i,j}^{(m)}$  if $i<k<j=l$ or $i=k<j<l,$\\
$$
X_{i,j}^{(m)} X_{k,l}^{(s)}=\sum\limits_{t=0}^{\min (m, s)} \bfv^{(m-t)(s-t)} X_{k,l}^{(s-t)} X_{i, l}^{(t)} X_{i,j}^{(m-t)}\text{ if $i<k=j<l,$} $$
$$X_{i,j}^{(m)} X_{k,l}^{(s)}=\sum\limits_{t=0}^{\min (m, s)}(-1)^t[t]^!_\vep(\bfv-\bfv^{-1})^t \bfv^{-(m+s) t+\frac{t(3 t+1)}{2}} X_{k,l}^{(s-t)} X_{k, j}^{(t)} X_{i, l}^{(t)} X_{i,j}^{(m-t)}
$$ if $i<k<j<l;$
\item[(qa2)]
$X_{i,j}^{(m)} \bar{X}_{k,l}=\bar{X}_{k,l} X_{i,j}^{(m)}$ if $i=k$, $j=l$, or $i<j<k<l$ or $k<l<i<j$ or $k<i<j<l,$
$$
\aligned
X_{i,j}^{(m)} \bar{X}_{k,l}&=  \bar{X}_{k,l} X_{i,j}^{(m)}+\bfv^{m-1}(\bfv-\bfv^{-1}) \bar{X}_{k, j} X_{i, l} X_{i,j}^{(m-1)}\\
  &-\bfv^{-m+1}(\bfv-\bfv^{-1}) X_{k, j} \bar{X}_{i, l} X_{i,j}^{(m-1)}    -\bfv^{-1}(\bfv-\bfv^{-1})^2 X_{k, j} \bar{X}_{i,j} X_{i, l} X_{i,j}^{(m-2)}
\endaligned
$$ if $i<k<l<j,$\\
$
X_{i,j}^{(m)} \bar{X}_{k,l}=\bfv^{-m} \bar{X}_{k,l} X_{i,j}^{(m)}
$ if $i=k<j<l,$\\
$X_{i,j}^{(m)} \bar{X}_{k,l}=\bfv^m \bar{X}_{k,l} X_{i,j}^{(m)}+\bar{X}_{i, l} X_{i,j}^{(m-1)}
$ if $i<k=j<l,$\\
$X_{i,j}^{(m)} \bar{X}_{k,l}=\bfv^m \bar{X}_{k,l} X_{i,j}^{(m)}-(\bfv-\bfv^{-1}) X_{k, j} \bar{X}_{i, l} X_{i,j}^{(m-1)}$  if $i<k<j=l,$\\
$
X_{i,j}^{(m)} \bar{X}_{k,l}=\bar{X}_{k,l} X_{i,j}^{(m)}-\bfv^{-m+1}(\bfv-\bfv^{-1}) X_{k, j} \bar{X}_{i, l} X_{i,j}^{(m-1)}
$ if $i<k<j<l,$\\
$X_{i,j}^{(m)} \bar{X}_{k,l}=\bfv^{-m} \bar{X}_{k,l} X_{i,j}^{(m)}+\bfv^{-1}(\bfv-\bfv^{-1}) \bar{X}_{k, j} X_{i, l} X_{i,j}^{(m-1)}$ if $k=i<l<j,$\\
$
X_{i,j}^{(m)} \bar{X}_{k,l}=\bfv^{-m} \bar{X}_{k,l} X_{i,j}^{(m)}-\bfv^{-1} \bar{X}_{k, j} X_{i,j}^{(m-1)}
$ if $k<i=l<j,$\\
$X_{i,j}^{(m)} \bar{X}_{k,l}=\bfv^m \bar{X}_{k,l} X_{i,j}^{(m)}
$ if $k<i<l=j,$\\
$X_{i,j}^{(m)} \bar{X}_{k,l}=\bar{X}_{k,l} X_{i,j}^{(m)}+\bfv^{m-1}(\bfv-\bfv^{-1}) \bar{X}_{k, j} X_{i, l} X_{i,j}^{(m-1)}$ if $k<i<l<j;$
\item[(qa3)]
$\bar{X}_{i,j}^2=-(\bfv-\bfv^{-1}) X_{i,j}^{(2)},$\\
$\bar{X}_{i,j}\bar{X}_{k,l}=-\bar{X}_{k,l} \bar{X}_{i,j}
$ if $i<j<k<l,$\\
$\bar{X}_{i,j}\bar{X}_{k,l}=-\bar{X}_{k,l} \bar{X}_{i,j}-(\bfv-\bfv^{-1})(\bar{X}_{k, j} \bar{X}_{i, l}+X_{k, j} X_{i, l})$ if $i<k<l<j,$\\
$\bar{X}_{i,j}\bar{X}_{k,l}=-\bfv \bar{X}_{k,l} \bar{X}_{i,j}-\bfv(\bfv-\bfv^{-1}) X_{k, j} X_{i, l}$ if $i=k<j<l,$\\
$\bar{X}_{i,j}\bar{X}_{k,l}=-\bfv \bar{X}_{k,l} \bar{X}_{i,j}+X_{i, l}$ if $i<k=j<l,$\\
$\bar{X}_{i,j}\bar{X}_{k,l}=-\bfv \bar{X}_{k,l} \bar{X}_{i,j}-(\bfv-\bfv^{-1}) X_{k, j} X_{i, l}$ if $i<k<j=l,$\\
$\bar{X}_{i,j}\bar{X}_{k,l}=-\bar{X}_{k,l} \bar{X}_{i,j}-(\bfv-\bfv^{-1}) X_{k, j} X_{i, l}$ if $i<k<j<l$.
\end{itemize}
Here in (qa2), (qa3), $X_{i,l}=X_{i,l}^{(1)}$ for $i<l$.

$(2)$ The superalgebra $\Unkmq$ is the $\mpK$-superalgebra generated by the even generators $X_{j,i}^{(m)}$ and the odd generators $\bar X_{j,i}$  $(1\leq i<j\leq n, m \in \mbn)$ subject to the relations (qb1)-(qb3) below:
\begin{itemize}
\item[(qb1)]
$X_{j,i}^{(m)}X_{j,i}^{(s)}=\big[{m+s\atop m}\big]_\vep X_{j,i}^{(m+s)},\quad
X_{j,i}^{(0)}=1,$\\
$X_{l,k}^{(s)} X_{j,i}^{(m)} = X_{j,i}^{(m)} X_{l,k}^{(s)}$  if $i<j<k<l$ or $i<k<l<j,$
\\
$
 X_{l,k}^{(s)} X_{j,i}^{(m)}=\bfv^{ms}  X_{j,i}^{(m)} X_{l,k}^{(s)}
$ if $i<k<j=l$ or $i=k<j<l,$
\\
$$
X_{l,k}^{(s)} X_{j,i}^{(m)}= \sum_{t=0}^{\min (m, s)} \bfv^{-(m-t)(s-t)} X_{j,i}^{(m-t)} X_{l,i}^{(t)} X_{l,k}^{(s-t)}
\text{ if $i<k=j<l,$} $$
$$
X_{l,k}^{(s)} X_{j,i}^{(m)} = \sum\limits_{t=0}^{\min (m, s)}(-1)^t[t]_\vep^!(\bfv^{-1}-\bfv)^t \bfv^{(m+s) t-\frac{t(3 t+1)}{2}} X_{j,i}^{(m-t)} X_{l,i}^{(t)} X_{j,k}^{(t)} X_{l,k}^{(s-t)}
$$ \text{ if $i<k<j<l;$}
\item[(qb2)]
$\bar{X}_{l,k} X_{j,i}^{(m)} = X_{j,i}^{(m)} \bar{X}_{l,k}$ if $i=k$, $j=l$, or $i<j<k<l$ or $k<l<i<j$ or $k<i<j<l,$
\\
$$
\begin{aligned}
\bar{X}_{l,k} X_{j,i}^{(m)} = & X_{j,i}^{(m)} \bar{X}_{l,k} +\bfv^{-m+1}(\bfv^{-1}-\bfv)  X_{j,i}^{(m-1)} X_{l,i} \bar{X}_{j,k}\\
& -\bfv^{m-1}(\bfv^{-1}-\bfv) X_{j,i}^{(m-1)} \bar{X}_{l,i} X_{j,k}-\bfv(\bfv^{-1}-\bfv)^2 X_{j,i}^{(m-2)}X_{l,i} \bar{X}_{j,i} X_{j,k}
\end{aligned}
$$ if $i<k<l<j,$
\\
$
\bar{X}_{l,k}X_{j,i}^{(m)}=\bfv^{m}  X_{j,i}^{(m)} \bar{X}_{l,k}
$ if $i=k<j<l,$
\\
$
\bar{X}_{l,k} X_{j,i}^{(m)} =\bfv^{-m}  X_{j,i}^{(m)} \bar{X}_{l,k} +  X_{j,i}^{(m-1)}\bar{X}_{l,i}
$ if $i<k=j<l,$
\\
$
\bar{X}_{l,k} X_{j,i}^{(m)} =\bfv^{-m}  X_{j,i}^{(m)} \bar{X}_{l,k} -(\bfv^{-1}-\bfv)   X_{j,i}^{(m-1)} \bar{X}_{l,i} X_{j,k}
$ if $i<k<j=l,$
\\
$
\bar{X}_{l,k} X_{j,i}^{(m)} = X_{j,i}^{(m)} \bar{X}_{l,k}-\bfv^{m-1}(\bfv^{-1}-\bfv) X_{j,i}^{(m-1)} \bar{X}_{l,i} X_{j,k}
$ if $i<k<j<l,$
\\
$
\bar{X}_{l,k} X_{j,i}^{(m)} =\bfv^m X_{j,i}^{(m)} \bar{X}_{l,k} +\bfv(\bfv^{-1}-\bfv) X_{j,i}^{(m-1)} X_{l,i} \bar{X}_{j,k}
$ if $k=i<l<j,$
\\
$
\bar{X}_{l,k} X_{j,i}^{(m)} =\bfv^m X_{j,i}^{(m)} \bar{X}_{l,k}-\bfv X_{j,i}^{(m-1)} \bar{X}_{j,k}
$ if $k<i=l<j,$
\\
$
\bar{X}_{l,k} X_{j,i}^{(m)} =\bfv^{-m} X_{j,i}^{(m)} \bar{X}_{l,k}
$ if $k<i<l=j,$
\\
$
\bar{X}_{l,k} X_{j,i}^{(m)} = X_{j,i}^{(m)} \bar{X}_{l,k} +\bfv^{-m+1}(\bfv^{-1}-\bfv)  X_{j,i}^{(m-1)} X_{l,i} \bar{X}_{j,k}
$ if $k<i<l<j;$
\item[(qb3)]
$
\bar{X}_{j,i}^2=-(\bfv^{-1}-\bfv) X_{j,i}^{(2)}
,$
\\
$\bar{X}_{l,k} \bar{X}_{j,i}=- \bar{X}_{j,i} \bar{X}_{l,k}
$ if $i<j<k<l,$
\\
$
\bar{X}_{l,k} \bar{X}_{j,i}=-\bar{X}_{j,i} \bar{X}_{l,k} -(\bfv^{-1}-\bfv)(\bar{X}_{l,i} \bar{X}_{j,k}+X_{l,i}X_{j,k} )
$ if $i<k<l<j,$
\\
$
\bar{X}_{l,k} \bar{X}_{j,i} =-\bfv^{-1} \bar{X}_{j,i} \bar{X}_{l,k}-\bfv^{-1}(\bfv^{-1}-\bfv) X_{l,i}X_{j,k}
$ if $i=k<j<l,$
\\
$
\bar{X}_{l,k}\bar{X}_{j,i}=-\bfv^{-1} \bar{X}_{j,i} \bar{X}_{l,k}+X_{l,i}
$ if $i<k=j<l,$
\\
$\bar{X}_{l,k} \bar{X}_{j,i}=-\bfv^{-1} \bar{X}_{j,i}\bar{X}_{l,k} -(\bfv^{-1}-\bfv)X_{l,i} X_{j,k}$ if $i<k<j=l,$
\\
$
\bar{X}_{l,k}\bar{X}_{j,i}=-\bar{X}_{j,i}\bar{X}_{l,k}-(\bfv^{-1}-\bfv)X_{l,i} X_{j,k}
$ if $i<k<j<l$.
\end{itemize}
Here in (qb2), (qb3), $X_{l,i}=X_{l,i}^{(1)}$ for $i<l$.

$(3)$ The superalgebra $\Unkzq$ is the $\mpK$-superalgebra generated by the even generators
$K_i, K_i^{-1}$, $\big[{K_i;c \atop t }\big]$ and the odd generators $K_{\bar i}$ $(1\leq i\leq n, c \in \mbz, t \in \mbn)$ subject to the relations (qc1)-(qc3) below:
\begin{itemize}
\item[(qc1)]
the generators $K_i, K_i^{-1}, \big[{K_i;c \atop t} \big]$ commute with each other,
\\
$K_i K_i^{-1}=1$, $\big[{K_i ; c \atop 0}\big]=1,$
\\
$\big[{K_i ; 0 \atop t }\big]\big[{K_i ;-t \atop {t'} }\big]=\sgpv{t+t'}
{t}\big[{K_i ; 0 \atop {t+t'} }\big]\quad(t, t^{\prime} \geq 0),$
\\
$\big[{K_i;c \atop t} \big]-\bfv^{-t}\big[{K_i;c+1 \atop t }\big]=-\bfv^{-(c+1)} K_i^{-1}\big[{K_i;c \atop t-1 }\big] \quad(t \geq 1)$,\\
$(\bfv-\bfv^{-1})\big[{K_i;0 \atop 1}\big]=K_i-K_i^{-1};$
\item[(qc2)]
$
K_i K_{\bar j}= K_{\bar j}K_i$,\quad  $K_i^{-1} K_{\bar j}= K_{\bar j}K_i^{-1},
$\quad $\big[{K_i;c \atop t }\big]K_{\bar j}=K_{\bar j} \big[{K_i;c \atop t} \big]
;$
\item[(qc3)]
$
K_{\bar{i}}^2=\bfv^{-1} K_i\big[{K_i;0 \atop 1}\big]-\bfv^{-1}(\bfv-\bfv^{-1})\big[{K_i;0 \atop 2}\big]
$,
\\
$
K_{\bar i}K_{\bar j}=-K_{\bar j}K_{\bar i} \quad (i\neq j).
$
\end{itemize}
\end{Lem}
The following result can be proved in a way similar to the proof of Proposition \ref{F}.
\begin{Prop}\label{Unkq}
The superalgebra $\Unkq$ is the $\mpK$-superalgebra generated by the
 even generators
$X_{i,j}^{(m)}, K_i, K_i^{-1}, \big[{K_i;c \atop t }\big],$
and the odd generators $\bar X_{i,j}$,
$K_{\bar i}$  $(1\leq i \neq j \leq n, c \in \mbz, m, t \in \mbn)$
subject to the
relations (qa1)-(qa3), (qb1)-(qb3), (qc1)-(qc3) together with the relations (qd1)-(qd7) below:
\begin{itemize}
\item[(qd1)]
$
X_{i,i+1}^{(m)} X_{j+1,j}^{(s)}=X_{j+1,j}^{(s)} X_{i,i+1}^{(m)}+\dt_{i,j}\sum\limits_{t=1}^{\min (m,s)} X_{i+1,i}^{(s-t)}\big[{K_i K_{i+1}^{-1};2t-m-s \atop t} \big] X_{i,i+1}^{(m-t)};
$
\item[(qd2)]
$
\bar X_{i,i+1} \bar X_{j+1,j} = -\bar X_{j+1,j} \bar X_{i,i+1}+\dt_{i,j}(
K_i\big[{K_{i+1};0\atop 1}\big]+K_{i+1}^{-1}\big[{K_{i};0\atop 1}\big]
+(\bfv-\bfv^{-1})K_{\bar i} K_{\ol{i+1}});
$
\item[(qd3)]
$
X_{i,i+1}^{(m)}K_j = \bfv^{-m(\delta_{i,j}-\delta_{i+1,j})}K_j X_{i,i+1}^{(m)},\quad
X_{i+1,i}^{(m)}K_j = \bfv^{m(\delta_{i,j}-\delta_{i+1,j})}K_j X_{i+1,i}^{(m)},
$
$$
\begin{aligned}
&X_{i,i+1}^{(m)} \left[K_j;c \atop t \right] =\left[K_j;c-m(\delta_{i,j}-\delta_{i+1,j}) \atop t \right] X_{i,i+1}^{(m)},\\
&X_{i+1,i}^{(m)} \left[K_j;c \atop t \right] =\left[K_j;c+m(\delta_{i,j}-\delta_{i+1,j}) \atop t \right] X_{i+1,i}^{(m)};
\end{aligned}
$$
\item[(qd4)]
$
\bar X_{i,i+1}K_j = \bfv^{-(\delta_{i,j}-\delta_{i+1,j})}K_j \bar X_{i,i+1},$\\
$\bar X_{i+1,i}K_j = \bfv^{\delta_{i,j}-\delta_{i+1,j}}K_j \bar X_{i+1,i},
$
$$
\begin{aligned}
&\bar X_{i,i+1} \left[K_j;c \atop t \right] =\left[K_j;c-(\delta_{i,j}-\delta_{i+1,j}) \atop t \right] \bar X_{i,i+1},\\
&\bar X_{i+1,i} \left[K_j;c \atop t \right] =\left[K_j;c+(\delta_{i,j}-\delta_{i+1,j}) \atop t \right] \bar X_{i+1,i};
\end{aligned}
$$
\item[(qd5)]
$
X_{i,i+1}^{(m)} \bar X_{j+1,j}=\bar X_{j+1,j} X_{i,i+1}^{(m)},\quad X_{i+1,i}^{(m)} \bar X_{j,j+1}=\bar X_{j,j+1} X_{i+1,i}^{(m)} \quad \text{if }  i\neq j,
$
$$
\begin{aligned}
X_{i,i+1}^{(m)} \bar X_{i+1,i} =& \bar X_{i+1,i} X_{i,i+1}^{(m)}-\bfv^{m-1}K_{\ol{i+1}}K_{ i}^{-1}X_{i,i+1}^{(m-1)}\\
& +\bfv^{-m+1}K_{i+1}^{-1}K_{\bar i}X_{i,i+1}^{(m-1)} -\bar X_{i,i+1}K_{i+1}^{-1}K_{i}^{-1}X_{i,i+1}^{(m-2)},
\end{aligned}
$$
$$
\begin{aligned}
X_{i+1,i}^{(m)} \bar X_{i,i+1} =& \bar X_{i,i+1} X_{i+1,i}^{(m)}-\bfv^{m-1}X_{i+1,i}^{(m-1)}K_{\bar i}K_{ i+1}\\
& +\bfv^{-m+1}X_{i+1,i}^{(m-1)}K_{i}K_{\ol{ i+1}} +X_{i+1,i}^{(m-2)}K_{i}K_{i+1}\bar X_{i+1,i};
\end{aligned}
$$
\item[(qd6)]
$
X_{i,i+1}^{(m)} K_{\bar j} =K_{\bar j} X_{i,i+1}^{(m)}, \quad
X_{i+1,i}^{(m)} K_{\bar j} =K_{\bar j}X_{i+1,i}^{(m)} \quad \text{if } j\neq i,i+1,
$
\\
$
X_{i,i+1}^{(m)} K_{\bar i} =\bfv^{-m} K_{\bar i} X_{i,i+1}^{(m)}-K_i^{-1}\bar X_{i,i+1} X_{i,i+1}^{(m-1)},$\\
$K_{\ol {i+1}}X_{i+1,i}^{(m)} =\bfv^{-m}X_{i+1,i}^{(m)} K_{\ol {i+1}} + X_{i+1,i}^{(m-1)}\bar X_{i+1,i}K_{{i+1}},
$
\\
$
X_{i,i+1}^{(m)} K_{\ol {i+1}} =\bfv^{m} K_{\ol {i+1}} X_{i,i+1}^{(m)}+K_{{i+1}}^{-1}\bar X_{i,i+1} X_{i,i+1}^{(m-1)},$\\
$K_{\bar i}X_{i+1,i}^{(m)} =\bfv^{m}X_{i+1,i}^{(m)} K_{\bar i} - X_{i+1,i}^{(m-1)}\bar X_{i+1,i}K_i;
$
\item[(qd7)]
$
\bar X_{i,i+1}K_{\bar j} =-K_{\bar j} \bar X_{i,i+1}, \quad
\bar X_{i+1,i} K_{\bar j} =-K_{\bar j}\bar X_{i+1,i} \quad \text{if } j\neq i,i+1,
$\\
$
K_{\bar i}\bar X_{i,i+1} + \bfv \bar X_{i,i+1}K_{\bar i}=X_{i,i+1}K_i^{-1},\quad \bfv K_{\ol{i+1}}\bar X_{i,i+1} + \bar X_{i,i+1}K_{\ol{i+1}}=K_{i+1}^{-1}X_{i,i+1},$\\
$K_{\bar i}\bar X_{i+1,i} + \bfv \bar X_{i+1,i}K_{\bar i} = X_{i+1,i}K_i ,\quad \bfv K_{\ol {i+1}}\bar X_{i+1,i} + \bar X_{i+1,i} K_{\ol {i+1}} = K_{i+1} X_{i+1,i}.
$
\end{itemize}
Here in  {(qd1)}
$$\gp{K_i K_{i+1}^{-1};c}{t}=\sum_{0\leq j\leq t}\gpv{c}{j}\bfv^{|c|(t-j)}(K_i K_{i+1}^{-1})^{(-1)^{\dt_{c,|c|}}j}\gp{K_i K_{i+1}^{-1};0}{t-j},$$
$$\gp{K_i K_{i+1}^{-1};0}{l}=\sum_{0\leq s\leq l}(-1)^sK_i^sK_{i+1}^{l-s}
\gp{K_i;0}{l-s}\gp{K_{i+1};-1+s}{s},$$
and in (qd7) $X_{i,i+1}=X_{i,i+1}^{(1)}$, $X_{i+1,i}= X_{i+1,i}^{(1)}$.
\end{Prop}

\subsection{The modified quantum superalgebra $\dUnkq$}
Let $\dUnkq=\dUnzq\ot_\sZ\mpK$.
For  $x\in\dUnzq$ we  shall denote the images of $x$ in  $\dUnkq$ by the same letter.

Let $\tUnkpq$ (resp. $\tUnkmq$)  be the $\mpK$-subalgebra of $\Unkq$
generated by $E_j^{(k)}$, $E_{\bar{j}}$, $K_{\bar{i}}$ (resp. $F_j^{(k)}$, $F_{\bar{j}}$, $K_{\bar{i}}$) for $1\leq i\leq n$, $1\leq j<n$ and $k\in\mbn$.
For $\nu\in\mbz\Pi(n)$ let
$$\tUnq_{\mpK,\nu}^{+,0}=\tUnkpq\cap U_{{\vep}}(\qn)_{\mpK,\nu},\quad \tUnq_{\mpK,\nu}^{-,0}=\tUnkmq\cap U_{{\vep}}(\qn)_{\mpK,\nu},$$
where
$\Unknuq=(\Uq_{\msQ,\nu}\cap\Unzq)\ot_\sZ\mpK.$
The following result can be proved in a way similar to the proof of \cite[31.1.3]{Lubk} by using \cite[\S7]{DW15}.
\begin{Lem}\label{dUnkq}
The superalgebra $\dUnkq$ is the superalgebra over $\mpK$ generated by the symbols
$x1_\la x'$, $x'1_\la x$ with $x\in\tUnq^{+,0}_{\mpK,\nu}$ and $x'\in\tUnq^{-,0}_{\mpK,\nu'}$ for $\la\in\mbzn$, $\nu,\nu'\in\mbz\Pi(n)$,  subject to the following relations
\begin{itemize}
\item[(qe1)] $E_i^{(a)}1_\la F_j^{(b)}=F_j^{(b)}1_{\la+a\al_i+b\al_j}E_i^{({a})}$ for $i\not=j;$\\
 $E_i^{(a)}1_{-\la}F_i^{(b)}=\sum_{t\geq 0}\big[{{a+b-\la_i+\la_{i+1}}\atop t}\big]_\vep
F_i^{(b-t)}1_{-\la+(a+b-t)\al_i}E_i^{(a-t)};$\\
 $F_i^{(b)}1_{\la}E_i^{(a)}=\sum_{t\geq 0}\big[{{a+b-\la_i+\la_{i+1}}\atop t}\big]_\vep
E_i^{(a-t)}1_{\la-(a+b-t)\al_i}F_i^{(b-t)};$
\item[(qe2)] $E_i^{(m)}1_{\la-\al_j}F_{\bar j}=\dt_{i,j}((\vep^{-\la_{i+1}}K_{\bar i}-\vep^{-\la_i}K_{\ol{i+1}})E_i^{(m-1)}1_\la-\vep^{-\la_i-\la_{i+1}}E_{\bar i}E_i^{(m-2)}1_\la)+F_{\bar j}1_{\la+m\al_i}
E_i^{(m)};$\\
 $E_{\bar i}1_{\la-\al_i}F_{j}^{(m)}=\dt_{i,j}(1_{\la}F_j^{(m-1)}(\vep^{{\la_{j+1}}}K_{\bar j}-\vep^{{\la_j}}K_{\ol{j+1}})-\vep^{{\la_j+\la_{j+1}}}1_\la F_j^{(m-2)}F_{\bar j})+F_{j}^{(m)}1_{\la+m\al_j}
E_{\bar i};$
\item[(qe3)] $E_{\bar i}1_{\la-\al_j}F_{\bar j}+F_{\bar j}1_{\la+\al_i}E_{\bar i}=\dt_{i,j}
([\la_i+\la_{i+1}]_\vep 1_\la+(\vep-\vep^{-1})K_{\bar i}K_{\ol{i+1}}1_\la);$
\item[(qe4)] $x1_\la=1_{\la+\nu}x$, $x'1_\la=1_{\la-\nu}x'$ for $x\in\tUnq^{+,0}_{\mpK,\nu},$ $x'\in\tUnq^{-,0}_{\mpK,-\nu};$
\item[(qe5)] $(x1_{\la})(1_{\la'}x')=\dt_{\la,\la'}x1_{\la} x'$,
$(x'1_{\la})(1_{\la'}x)=\dt_{\la,\la'}x'1_{\la} x$ for $x\in\tUnq^{+,0}_{\mpK,\nu},$ $x'\in\tUnq^{-,0}_{\mpK,\nu'};$
\item[(qe6)] $(x1_{\la})(1_{\la'}y)=\dt_{\la,\la'}1_{\la+\nu}(xy)$,
$(x'1_{\la})(1_{\la'}y')=\dt_{\la,\la'}1_{\la-\nu}(x'y')$ for
$x\in\tUnq_{\mpK,\nu}^{+,0}$, $y\in\tUnq_{\mpK,\mu}^{+,0}$,
$x'\in\tUnq_{\mpK,-\nu}^{-,0}$, $y'\in\tUnq_{\mpK,-\mu}^{-,0};$
\item[(qe7)] $(rx+r'y)1_{\la}=rx1_\la+r'y1_\la,$ $(rx'+r'y')1_{\la}=rx'1_\la+r'y'1_\la$
    for
$x,y\in\tUnq_{\mpK,\nu}^{+,0}$,
$x',y'\in\tUnq_{\mpK,-\nu}^{-,0}$  and $r,r'\in\mpK$.
\item[ {(qe8)}]  {$K_{\bar i}^{\,2}1_\lambda=[\lambda_i]_{\varepsilon^2}1_\lambda$ for $1\le i\le n$ and $\lambda\in\mbzn$.}
\end{itemize}
\end{Lem}
\subsection{Quantum Frobenius morphism at a root of unity}
Assume that $l>1$ is odd and $\Phi_l(\bfv)=0$ in $\mpK$,
where $\Phi_l$ is the $l$th cyclotomic polynomial.
By Proposition \ref{Unkq} we obtain the following result.
\begin{Prop}\label{quantum Frobenius morphism}
There is a natural $\mpK$-algebra homomorphism (quantum Frobenius morphism)
$\ti\sfF:\Unkq\ra\Unk$
such that
$$\ti\sfF(X_{i,j}^{(m)})=
\begin{cases}
x_{i,j}^{(m/l)}&\text{if $l|m$}\\
0&\text{otherwise,}
\end{cases}
\ti\sfF(\gp {K_i;0} t)=
\begin{cases}
\bpa {h_i} {t/l}&\text{if $l|t$}\\
0&\text{otherwise,}
\end{cases}
$$
$\ti\sfF(K_i^{\pm 1})=1$, $\ti\sfF(\bar X_{i,j})=0$, $\ti\sfF(K_{\bar i})=0$ for $1\leq i \neq j \leq n$, $m, t \in \mbn$.
\end{Prop}

\section{Presentations of the quantum queer schur superalgebra $\Qrkq$}
\subsection{The auxiliary algebra $\Knrq$}
For $r\in \mbn$, let  $\Knrq=\Unzq/J_r,$
where $J_r$ is the two-sided ideal of $\Unzq$ generated by the elements
$
1-\sum_{\nu\in\La(n,r)}\gp K\nu, \  K_i \gp K\la- \q^{\la_i}\gp K\la,\  \big[{K_i;0\atop t}\big]\gp K\la-\big[{\la_i\atop t}\big]\gp K\la,\ K_{\bar{i}} \gp K\mu$
for $1\leq i\leq n$, $t\in\mbn$ and $\la,\mu \in\La(n,r)$ with $\mu_i=0$. We will prove in
Theorem \ref{ker1q} that $\Knrq$ is isomorphic to the algebra $\Qrzq$.

\subsection{Basic identities and a spanning set}
By abuse of notation, we denote the images of $X_{i,j}^{(m)}$, $\bar X_{i,j}$,
 $\sgp {K_i;0} t$, $K_{\bar i}$, $\sgp{K}\la$, $\Eap$, $\Faf$, etc. in $\Knrq$ by the same letters.
By \cite[(5.6)]{DW15}  we have the following result.
\begin{Lem}\label{Omega}
There is an unique superalgebra anti-automorphism $\Omega$ on $\Knrq$ such that
$\Omega(\q)=\q^{-1}$, $\Omega(K_i^{\pm 1})=K_i^{\mp 1}$, $\Omega(\sgp{K_i;0} t)=\sgp{K_i;0} t$, $\Omega(E_i^{(m)})=F_i^{(m)}$, $\Omega(F_i^{(m)})=E_i^{(m)}$, $\Omega(K_{\bar i})=K_{\bar i}$, $\Omega(E_{\bar i})=F_{\bar i}$, $\Omega(F_{\bar i})=E_{\bar i}$. Furthermore, we have $\Omega(X_{i,j}^{(m)})=X_{j,i}^{(m)},\Omega(\bar X_{i,j})=\bar X_{j,i}$.
\end{Lem}

Let $\Unzqe$ be the $\sZ$-subalgebra of  {$\Unzq$ generated by}
$K_i^{\pm 1}$,  $\big[{K_i;0\atop t}\big]$, $E_j^{(m)}$, $F_j^{(m)}$ for
$1 \leq i \leq n$,  $1\leq j\leq n-1$ and $t,m \in \mbn$.
By \cite[(5.16)]{DW15} the algebra $\Unzqe$ is isomorphic to the Lusztig integral form of quantum $\frak{gl}_n$. Therefore by \cite[Lem. 4.1, 4.2 \& 4.3]{FG}, we have the following result.
\begin{Lem}\label{Kla Kmu}
$(1)$
Let $\la,\mu\in\Lanr$, $1\leq i\leq n$, $c\in\mbz$ and $t\in\mbn$. Then we have in $\Knrq$:
$$\gp K\la\gp K\mu=\dt_{\la,\mu}\gp K\la,\  \gp{K_i;c}t \gp K\la=\bigg[{\la_i+c\atop t}\bigg]\gp K\la.$$

$(2)$ If $\nu\in\mbnn$ is such that $\sg(\nu)>r$ then we have in $\Knrq$, $\sgp K\nu=0$.
\end{Lem}


\begin{Lem}\label{laj<mq}
Let $\la \in \Lanr$, $1\leq i \neq j \leq n$ and $m\in \mbn$.
Then we have in $\Knrq$
\begin{equation*}
  \begin{split}
     X_{i,j}^{(m)}\gp K\la = & \begin{cases}
    \gp K {\la+m\al_{i,j}}X_{i,j}^{(m)} &{\text{if $\la+m\al_{i,j}\in\La(n,r)$},} \\
0 &{\text{otherwise}},
\end{cases} \\
      \gp K\la X_{j,i}^{(m)} = & \begin{cases}
X_{j,i}^{(m)}\gp K{\la+m\al_{i,j}} &{\text{if $\la+m\al_{i,j}\in\La(n,r)$},}\\
 0&{\text{otherwise}}.
\end{cases}
  \end{split}
\end{equation*}
\end{Lem}
\begin{proof}
For $ 1\leq s \leq n$  we have  in $\Unzq$
$
  K_s X_{i,j}^{(m)} K_s^{-1}= \q^{m(\delta_{i,s}-\delta_{j,s})}X_{i,j}^{(m)}
  $
It follows that in $\Unzq$,
  \begin{equation}\label{formulas in Unzq}
  \begin{split}
     X_{i,j}^{(m)} \gp {K_s;c} t & =\gp {K_s;c+m(-\delta_{i,s}+\delta_{j,s})} t X_{i,j}^{(m)}
  \end{split}
  \end{equation}
for $c\in \mbz$ and $t \in \mbn$. Therefore by
 Lemma \ref{Kla Kmu} (1), we have in $\Knrq$,
\begin{equation*}
\begin{split}
\prod_{l\not=i,j}\gp{K_l;0}{\la_l}\cdot
\gp{K_i;0}{\la_i+m} X_{i,j}^{(m)} \gp K\la &=X_{i,j}^{(m)}\prod_{l\not=i,j}
\gp{K_l;0}{\la_l}\gp{K_i;m}{\la_i+m}\gp K\la \\
&=X_{i,j}^{(m)}\prod_{l\not=i,j}
\gp{\la_l}{\la_l}\gp{\la_i+m}{\la_i+m}\gp K\la \\
&=X_{i,j}^{(m)}\gp K\la.
\end{split}
\end{equation*}

If $\la+m\al_{i,j}\not\in\Lanr$, then we have $\la_j<m$. This implies that
$\sum_{l\not=i,j}\la_l+\la_i+m>\sg(\la)=r$. It follows from Lemma \ref{Kla Kmu} (2) that $\prod_{l\not=i,j}\sgp{K_l;0}{\la_l}\cdot
\sgp{K_i;0}{\la_i+m}=0$, and hence
$$X_{i,j}^{(m)}\gp K\la=
\prod_{l\not=i,j}\gp{K_l;0}{\la_l}\cdot
\gp{K_i;0}{\la_i+m} X_{i,j}^{(m)}\gp K\la=0.
$$
Thus we have
\begin{equation}\label{Kla Xjim=0}
 \gp K\la X_{j,i}^{(m)}=\Omega\big(X_{i,j}^{(m)}\gp K\la\big) =0.
\end{equation}

We now assume that $\la+m\al_{i,j} \in\Lanr$. Then we have $\la_j\geq m$. By \eqref{formulas in Unzq} and  Lemma \ref{Kla Kmu}(1) we have in $\Knrq$
\begin{equation*}
\begin{split}
X_{i,j}^{(m)}\gp K\la  &=\prod_{l\neq i,j}\left[{K_l;0\atop\la_l}\right]
\left[{K_i;-m\atop\la_i}\right]\left[{K_j;m\atop\la_j}\right]
X_{i,j}^{(m)} \\
&=\sum_{\mu\in\La(n,r)}
\prod_{l\neq i,j}\gp{K_l;0}{\la_l}
\left[{K_i;-m\atop\la_i}\right]\left[{K_j;m\atop\la_j}\right]\gp K\mu
X_{i,j}^{(m)} \\
&=\sum_{\mu\in\La(n,r)}\prod_{l\neq i,j}\left[{\mu_l\atop\la_l}\right]
\left[{\mu_i-m\atop\la_i}\right]\left[{\mu_j+m\atop\la_j}\right]\gp K\mu
X_{i,j}^{(m)} .
\end{split}
\end{equation*}
Hence by \eqref{Kla Xjim=0} we have
$$X_{i,j}^{(m)}\gp K\la =\sum_{\mu\in\La(n,r)\atop\mu_i\geq m}\prod_{l\neq i,j}\left[{\mu_l\atop\la_l}\right]
\left[{\mu_i-m\atop\la_i}\right]\left[{\mu_j+m\atop\la_j}\right]\gp K\mu
X_{i,j}^{(m)}.$$
If $\mu\in\La(n,r)$ is such that $\mu_i\geq m$ and $\prod_{l\neq i,j}\big[{\mu_l\atop\la_l}\big]
\big[{\mu_i-m\atop\la_i}\big]\big[{\mu_j+m\atop\la_j}\big] \not=0 $
then $\mu-m\al_{i,j}\geq\la$. Hence, since $\la,\mu\in\La(n,r)$, we have
$\mu=\la+m\al_{i,j}$. Therefore we have
$X_{i,j}^{(m)}\sgp K\la  =\sgp K{\la+m\al_{i,j}}
X_{i,j}^{(m)} $. Consequently, we have $\sgp K \la X_{j,i}^{(m)} =
\Omega(X_{i,j}^{(m)}\sgp K \la) =\Omega(\sgp K {\la+m\al_{i,j}}
X_{i,j}^{(m)}) =X_{j,i}^{(m)}\sgp K {\la+m\al_{i,j}} $. The proof is completed.
\end{proof}

\begin{Lem}\label{laj>=mq}
Let $\la\in\La(n,r)$, $1 \leq i\neq j \leq n$ and $m\in\mbn$.
Then we have in $\Knrq$
\begin{equation*}
  \begin{split}
      \bar X_{i,j}\gp K\la&=  \begin{cases}
\gp K{\la+\al_{i,j}}\bar X_{i,j} &{\text{if $\la+\al_{i,j}\in\La(n,r)$},} \\
0 &{\text{otherwise}},
\end{cases} \\
     \gp K\la \bar X_{j,i} &=  \begin{cases}
\bar X_{j,i}\gp K{\la+\al_{i,j}} &{\text{if $\la+\al_{i,j}\in\La(n,r)$},}\\
0 &{\text{otherwise}}.
\end{cases}\\
  \end{split}
\end{equation*}
\end{Lem}
\begin{proof}
Since
$   K_s \bar X_{i,j}  K_s^{-1}= \q^{ \delta_{i,s}-\delta_{j,s} }\bar X_{i,j} $
we have in $\Unzq$,
  \begin{equation}\label{bar Xij Ksct}
  \begin{split}
     \bar X_{i,j} \gp {K_s;c} t  &=\gp {K_s;c -\delta_{i,s}+\delta_{j,s} } t \bar X_{i,j}
  \end{split}
  \end{equation}
for $c\in \mbz$ and $t \in \mbn$.
Hence by Lemma \ref{Kla Kmu} (1)  we have in $\Knrq$,
$$
\prod_{l\not=i,j}\gp{K_l;0}{\la_l}\cdot
\gp{K_i;0}{\la_i+1} \bar X_{i,j}  \gp K\la  =\bar X_{i,j} \prod_{l\not=i,j}
\gp{K_l;0}{\la_l}\gp{K_i;1}{\la_i+1}\gp K\la=\bar X_{i,j} \gp K\la.$$

If $\la+\al_{i,j}\not\in\Lanr$ then we have $\la_j<1$. By Lemma \ref{Kla Kmu}(2) we have $\prod_{l\not=i,j}\sgp{K_l;0}{\la_l}\cdot
\sgp{K_i;0}{\la_i+1}=0$, and hence
$$\bar X_{i,j}\gp K \la=
\prod_{l\not=i,j}\gp{K_l;0}{\la_l}\cdot
\gp{K_i;0}{\la_i+1} \bar X_{i,j}\gp K\la=0.
$$
Therefore we have $\sgp K\la \bar X_{j,i}=\Omega(\bar X_{i,j}\sgp K \la) =0$.

If $\la+\al_{i,j} \in\Lanr$ then we have $\la_j\geq 1$.   By \eqref{bar Xij Ksct} and Lemma \ref{Kla Kmu}
  we have in $\Knrq$
\begin{equation*}
\begin{split}
\bar X_{i,j} \gp K\la  &  =\sum_{\mu\in\La(n,r)}
\prod_{l\neq i,j}\gp{K_l;0}{\la_l}
\left[{K_i;-1\atop\la_i}\right]\left[{K_j;1\atop\la_j}\right]\gp K\mu
\bar X_{i,j}  \\
&=\sum_{\mu\in\La(n,r)\atop\mu-\al_{i,j}\geq \la}\prod_{l\neq i,j}\left[{\mu_l\atop\la_l}\right]
\left[{\mu_i-1\atop\la_i}\right]\left[{\mu_j+1\atop\la_j}\right]\gp K\mu
\bar X_{i,j}\\
&= \gp K{\la+ \al_{i,j}}
\bar X_{i,j}.
\end{split}
\end{equation*}
Therefore, we have $\sgp K \la\bar X_{j,i}  =
\Omega(\bar X_{i,j}\sgp K \la) =\Omega(\sgp K {\la+\al_{i,j}}
\bar X_{i,j} ) =\bar X_{j,i} \sgp K {\la+\al_{i,j}} $.
The proof is completed.
\end{proof}

For simplicity, we set $\sgp K\la=0$ if $\la_i<0$ for some $1\leq i\leq n$.
Combining Lemma \ref{laj<mq} with \ref{laj>=mq}  yields the following result.
\begin{Lem}\label{formulas in Knrq}
For $A\in\Mn$ and $\la\in\mbzn$ with $\sum_{1\leq i\leq n}\la_i=r$ we have  in $\Knrq$
\begin{equation*}
\begin{split}
 \Eap\gp K\la& =\gp K {\la+\ro(A^+)-\co(A^+)}\Eap,\\\
 \Faf\gp K\la& =\gp K {\la+\ro(A^-)-\co(A^-)}\Faf.
\end{split}
\end{equation*}
\end{Lem}

We define the degree of the generators $X_{i, j}^{(m)}, \bar{X}_{i,j}, K_{\bar{i}},\sgp {K_i;0} t$ for $\Unzq$ via
$$
\deg' (X_{i, j}^{(m)})=2m|j-i|, \  \deg'(\bar{X}_{i, j})=2|j-i|, \  \deg'(K_{\bar{i}})=1, \ \deg'(K^{\pm 1}_i)=\deg'(\gp {K_i;0} t)=0,
$$
for $1 \leq i \neq j \leq n, m \in \mbn$ (see \cite[Rem. 8.3]{DW15}). Then we have
$$
\deg'(\ttu^\q_{A,\dt})=\deg'(A):=a_{11}^1+\ldots +a_{nn}^1+2\sum_{1\leq i\neq j\leq n}a_{ij}|i-j|
$$
where $A\in M_n(\mbn|\mbz_2)$ and $\dt\in\mbz_2^n$.

Let $\frak M^\q$ be the set of the monomials in $X_{i,j}^{(m)},\bar X_{i,j},  K_{\bar i}, K^{\pm 1}_i, \sgp {K_i;0} t$. If $\frak m^\q \in \frak M^\q \han \Unzq$ then
by Proposition \ref{basis of Unzq}, $\frak m^\q$ can be uniquely written as $\sZ$-linear combinations of base element $\ttu^\q_{A,\dt}$ with $A\in \Mn, \dt \in \mbzn_2$.
Then $\deg' (\frak m^\q)$ is defined to be the highest degree of the terms
$\ttu^\q_{A,\dt}$ appearing in $\frak m^\q$. For any two monomials $\frak m^\q_1, \frak m^\q_2 \in \frak M^\q$, we have $\deg'(\frak m^\q_1  \frak m^\q_2)\leq \deg'(\frak m^\q_1)+\deg'(\frak m^\q_2)$.

Recall the set $\Mn'$ defined in \eqref{Mn'}. For
$A\in \Mn'$ and $\la \in \Lanr$
let
$$\frak m^\q_{A,\la} :=\Faf\gp K\la \bar K_{A_1^0} \Eap\in\Knrq.$$
For $k \in \mbn$, let
$\mathcal W^\q_k$ be the $\sZ$-submodule of $\Knrq$ spanned as a $\sZ$-module by the elements $\ttm^\q_{A,\la}$ with $A\in \Mn'$, $\deg'(A)\leq k$ and $\la \in \Lanr .$
 {Set $\mathcal W^\q_{-1}=0$.}

\begin{Lem}\label{monomialq}
$(1)$ Let $0\not=\frak m^\q \in \frak M^\q$. Then we have, in $\Knrq$,
$\frak m^\q \in \mathcal W^\q_{\deg' (\frak m^\q)}$.

$(2)$ For $A \in \Mn'$ with $\deg' (A)=k$,  we have in $\Knrq$,
$$  \Faf \bar K_{A_1^0} \Eap  \equiv \pm {\q^s} \Eap \bar K_{A_1^0} \Faf   \mod \mathcal W^\q_{k-1}.  $$
 {Here $s\in\mbz$.}
\end{Lem}
\begin{proof}
By Proposition \ref{basis of Unzq} and \cite[\S7]{DW15}, we conclude that,
in $\Unzq$, $\frak m^\q$ is a $\sZ$-linear combination of $\ttu^\q_{A,\dt}$ for $A\in \Mn$ and $\dt\in\mbz_2^n$ with $\deg' (A) \leq \deg' (\frak m^\q)$. By definition
 we have in $\Knrq$
\begin{equation}\label{Kidti K A00}
\prod_{1\leq i\leq n}K_i^{\dt_i}\gp K {A_0^0}=\sum_{\la \in \Lanr}
\prod_{1\leq i\leq n}K_i^{\dt_i}\gp K {A_0^0}
 \gp K\la
  = { {\displaystyle\sum_{\la\in\Lanr}}}\prod_{1\leq i\leq n}\q^{\la_i\dt_i}\gp \la {A_0^0}
 \gp K\la.
\end{equation}
Therefore we have $\frak m^\q \in \mathcal W^\q_{\deg'( \frak m^\q)}.$ The assertion (1) follows.
 The assertion (2) follows from \cite[Rem. 8.3]{DW15}.
\end{proof}

Let $\frak M^\q_r=\{\ttm^\q_{A,\la}     \mid
A\in\Mn',\,\la\in\Lanr,\,\la\geq\bfsg(A)\}$.
\begin{Prop}\label{reductionq}
The algebra $\Knrq$ is spanned as a $\sZ$-module by the elements in $\frak M^\q_r$.
\end{Prop}
\begin{proof}
By Proposition \ref{basis of Unzq} and \eqref{Kidti K A00} the algebra $\Knrq$ is generated as a $\sZ$-module by the elements
$\ttm^\q_{A,\la}$ for $A\in\Mn'$ and $\la\in\La(n,r) .$
Therefore, to prove the proposition, it is enough to show that if $\la\in\La(n,r)$ and $\la_i< \sg_i(A)$ for some $i$, then
$\frak m^\q_{A,\la} \in\Knrq'$,
where $\Knrq'$ is the $\sZ$-submodule of $\Knrq$ spanned by the elements in $\frak M^\q_r$.
We argue by induction on $\deg'(A)$. When $\deg'(A)=0$, the result is trivial.
Now we assume that $\deg'(A) {\geq1}$ and let $i$ be the biggest $i$ such that $\la_i< \sg_i(A)$.
By definition we have
$
\Eap=\frak m^\q_1\cdot\frak m^\q_2 \ \text{  and  }  \ \Faf=\frak n^\q_2\cdot\frak n^\q_1,
$ where
$\frak m^\q_1=M_{n-1}(A^+)M_{n-2}(A^+)\cdots M_{i}(A^+)$,
$\frak m^\q_2=M_{i-1}(A^+)M_{i-2}(A^+)\cdots M_{1}(A^+)$,
$\frak n^\q_1=M_{i}'(A^-)M_{i+1}'(A^-)\cdots M_{n-1}'(A^-)$,
$\frak n^\q_2=M_1'(A^-)M_{2}'(A^-)\cdots M_{i-1}'( {A^-})$.
Let $C=(a_{k,l}^0\mid a_{k,l}^1)_{i\leq k,l\leq n}$ be the submatrix of $A$ at the bottom right corner.
By Lemma \ref{formulas in Knrq} and \ref{monomialq}(2) we have in $\Knrq$
\[
\begin{split}
\frak m^\q_{A,\la}&=\frak n^\q_2 \Fcf\gp K\la \bar K_{A_1^0}
\Ecp  \frak m^\q_2 = \frak n^\q_2 \gp K{\la'}(\Fcf \bar K_{A_1^0}
\Ecp) \frak m^\q_2\\
&= \frak n^\q_2 \gp K{\la'}((-1)^a {\q^s} \Ecp \bar K_{A_1^0} \Fcf + \frak f^\q)
\frak m^\q_2,
\end{split}
\]
where $a\in\mbz_2 {,\ s\in\mbz}$, $\la'=\la+\ro(C^-)-\co(C^-)$, $\frak f^\q   \in \mathcal W^\q_{k-1}$ and $k=\deg' (C^+) +\deg' (C^-) + a_{1,1}^1+\ldots +a_{n,n}^1 $.
Hence
by Lemma \ref{monomialq}(1) and the induction hypothesis, we have
\begin{equation}\label{mqAla-}
\frak m^\q_{A,\la}-(-1)^a {\q^s}\frak n^\q_2 \gp K{\la'} \Ecp \bar K_{A_1^0} \Fcf\ttm^\q_2  =
\frak n^\q_2 \gp K{\la'}\frak f^\q \ttm^\q_2  \in \mathcal W^\q_{\deg'(A)-1} \han \Knrq'.
\end{equation}
By Lemma \ref{formulas in Knrq} we have in $\Knrq$,
$\sgp K{\la'}\Ecp  =\Ecp \sgp K{\la''},$ where $\la''= \la+\ro(C^-)-\co(C^-)-\ro(C^+)+\co(C^+) $.
If $\la_i''<0$ then we have $\sgp K{\la''}=0$.
If $\la_i''\geq 0$ then we have $\la''_i=0$ and $a_{i,i}^1=1$, since $\la''_i=\la_i-\sigma_i(A)+a_{i,i}^1<a_{i,i}^1\leq 1$. It follows that
 $\sgp K{\la''} \bar K_{A_1^0}=0$.
Therefore by \eqref{mqAla-} we have $\ttm_{A,\la}^\q\in\Knrq'$.
The proof is complete.
\end{proof}

\subsection{Isomorphism with $\Qrq$}
By restricting the map $\Phi_{r}$ defined in \eqref{def of Phir} to $\Unzq$, we obtain a surjective superalgebra homomorphism
\begin{equation}\label{Phrz}
 \Phi_{r,\sZ}:\Unzq\ra\Qrzq.
\end{equation}
By \cite[Prop. 8.4 \& Th. 9.2]{DW15}, we have the following result.
\begin{Lem}\label{kerPhirz}
  For $\la \in \Lanr$, $1\leq i \leq n$ and $t\in \mbn$, we have
  \begin{itemize}
    \item [(1)] $1-\sum_{\la \in \Lanr}\sgp K\la \in \ker (\Phi_{r,\sZ}) ;$
    \item [(2)] $K_i  {\sgp K\la}- \q^{ \la_i}\sgp K\la \in \ker (\Phi_{r,\sZ}) ;$
    \item [(3)] $\big[{K_i;0\atop t}\big]\sgp K\la-\big[{\la_i\atop t}\big]\sgp K\la\in \ker (\Phi_{r,\sZ});$
    \item [(4)] $K_{\bar{i}} \sgp K\la \in \ker (\Phi_{r,\sZ}) $ if $\la_i=0$.
  \end{itemize}
\end{Lem}

By Lemma \ref{kerPhirz}, we have $\Phi_{r,\sZ}(J_r)=0$.
Hence the map $\Phi_{r,\sZ}:\Unzq\ra\Qrzq$ induces a surjective algebra homomorphism $\Phi_{r,\sZ}':\Knrq=\Unzq/J_r\ra\Qrzq.$
The following result is the super analogue of \cite[Th. 4.9]{FG}.
\begin{Thm}\label{ker1q}
The map $\Phi_{r,\sZ}'$ is a superalgebra isomorphism. In particular the kernel of $\Phi_{r,\sZ}$ is
generated by the elements
$
1-\sum_{\nu\in\La(n,r)}\sgp K\nu$, $K_i \sgp K\la- \q^{\la_i}\sgp K\la$, $\big[{K_i;0\atop t}\big]\sgp K\la-\big[{\la_i\atop t}\big]\sgp K\la$ and $K_{\bar{i}} \sgp K\mu$
for $1\leq i\leq n$, $t\in\mbn$ and $\la,\mu \in\La(n,r)$ with $\mu_i=0$.
\end{Thm}
\begin{proof}
By Proposition \ref{basisforUnrzq}, the set $\Phi_{r,\sZ}^{{\prime}}(\frak M^\q_r)$ forms a $\sZ$-basis of $\Qrzq$. Hence by Proposition  \ref{reductionq} we conclude that
the set $\frak M^\q_r$ forms a $\sZ$-basis of $\Knrq$. Therefore  $\Phi_{r,\sZ}'$ is a superalgebra isomorphism.
\end{proof}
\subsection{Isomorphism via $\dUnzq$}
The superalgebra homomorphism $\Phi_r:\Unq \rightarrow \Qrq$ induces a surjective superalgebra homomorphism
$
\dot \Phi_r: \dUnq \rightarrow \Qrq
$
such that
$$\dot \Phi_r(\pi_{\la,\mu}(u))=
\begin{cases}\sgp K \la \Phi_r(u) \sgp K  \mu &\text{if $\la,\mu\in\Lanr$}\\
0&\text{otherwise}.
\end{cases}
$$
 for $u\in \Unq$ and $\la, \mu \in \mbzn$.

By restricting the map $\dot \Phi_r$ to $\dUnzq$, we obtain a surjective superalgebra homomorphism
\begin{equation}\label{dPhrz}
 \dot \Phi_{r,\sZ}:\dUnzq\ra\Qrzq.
\end{equation}
Let $\dot J_r$ be the two sided ideal of $\dUnzq$ generated by the elements $ 1_\la$ and $ 1_\mu K_{\bar i}$ for $1\leq i \leq n, \la \notin \Lanr, \mu \in \Lanr $ with $\mu_i=0$.
By Lemma \ref{kerPhirz},
the map $\dot \Phi_{r,\sZ}$ induces a surjective superalgebra homomorphism
   $
  \dot \Phi_{r,\sZ}':\dUnzq/\dot J_r \rightarrow \Qrzq.
  $
For notational simplicity, we will denote, by abuse of notation, the images of $E_j^{(m)}   1_\la$, $F_j^{(m)}  1 _\la$, in $\dUnzq/\dot J_r$ by the same letters.
The following result is the super analogue of \cite[Th. 3.5]{FG}.

\begin{Thm}\label{ker2q}
The map $\dot\Phi_{r,\sZ}'$ is a superalgebra isomorphism.
In particular, the kernel of $\dot \Phi_{r,\sZ}$ is generated by the elements $ 1_\la$ and $ 1_\mu K_{\bar i}$ for $1\leq i \leq n$, $\la \notin \Lanr$ and $\mu \in \Lanr $ with $\mu_i=0$.
\end{Thm}
\begin{proof}
Using an argument similar to the proof of Lemma \ref{vir} we see that
there is a surjective superalgebra homomorphism
 $\bvi_r:\Unzq\ra\dUnzq/\dot J_r$  such that
$\bvi_r(u)=\sum_{\la\in\Lanr}u1_\la$ for $u\in\Unzq$.
For $\la\in\Lanr$ we have
 $\bvi_r\big(\gp K\la\big)=\sum_{\mu\in\Lanr,\,\mu\geq\la}
\gp\mu\la 1_\mu= {1_\la}.$
It follows that $\bvi_r(J_r)=0$. Hence $\bvi_r$ induces a surjective superalgebra homomorphism
  $$
  \bvi_r':\Knrq=\Unzq/{J_r} \rightarrow \dUnzq/\dot J_r.
  $$
Since $\Phi_{r,\sZ}'=\dot \Phi_{r,\sZ}'\circ \bvi_{r}'$, by Theorem \ref{ker1q} we conclude that  $\dot \Phi_{r,\sZ}'$ is a superalgebra isomorphism.
\end{proof}

\subsection{Presentation of $\Qrkq$}
Recall that  $\mpK$ is a commutative ring containing an invertible element $\ep$, and  $\mpK$ is regarded as a  $\sZ$-module by specializing
$\q$ to $\ep$.
Let $$ \Qrkq=\Qrzq\ot_\sZ\mpK.$$
The  map $\Phrz$  defined in \eqref{Phrz}
induces a surjective superalgebra homomorphism
$$\Phrk:=\Phrz\ot id: \Unkq\ra\Qrkq. $$
By Proposition \ref{Unkq} and Theorem \ref{ker1q}   we obtain the following result.
\begin{Thm}\label{ker of Phrk}
 The kernel of $\Phrk$ is generated by the elements $
1-\sum_{\nu\in\La(n,r)}\sgp K\nu$, $K_i \sgp K\la- \ep^{\la_i}\sgp K\la$, $\big[{K_i;0\atop t}\big]\sgp K\la-\big[{\la_i\atop t}\big]_\ep\sgp K\la$ and $K_{\bar{i}} \sgp K\mu$
for $1\leq i\leq n$, $t\in\mbn$ and $\la,\mu \in\La(n,r)$ with $\mu_i=0$.
Therefore the quantum queer Schur superalgebra $\Qrkq$ is generated by the
 even generators
$X_{i,j}^{(m)}, K_i, K_i^{-1}, \big[{K_i;c \atop t }\big],$
and the odd generators $\bar X_{i,j}$,
$K_{\bar i}$  $(1\leq i \neq j \leq n, c \in \mbz, m, t \in \mbn)$
subject to the
relations  (qa1)-(qa3), (qb1)-(qb3), (qc1)-(qc3), (qd1)-(qd7)
together with the following extra relations:
\begin{itemize}
\item[(qf1)]
$1=\sum_{\nu\in\La(n,r)}\sgp K\nu$,
\item[(qf2)]
$K_i \sgp K\la=\ep^{\la_i}\sgp K\la$, $\big[{K_i;0\atop t}\big]\sgp K\la=\big[{\la_i\atop t}\big]_\ep\sgp K\la$ for $1\leq i\leq n$, $t\in\mbn$ and $\la \in\La(n,r)$,
\item[(qf3)]
$K_{\bar{i}} \sgp K\mu=0$ for $1\leq i\leq n$ and $\mu \in\La(n,r)$ with $\mu_i=0$.
\end{itemize}
\end{Thm}

\subsection{Second presentation of $\Qrkq$}

The  map $\dPhrz$ defined in \eqref{dPhrz}
induces a surjective superalgebra homomorphism
 $\dPhrk:=\dPhrz\ot id: \dUnkq\ra\Qrkq.$
By Proposition \ref{Unkq}, Lemma \ref{dUnkq} and Theorem  \ref{ker2q}  we obtain the following result. Entirely similar results hold for the quantum Schur superalgebra.

\begin{Thm}\label{ker of dPhrk}
 The kernel of $\dPhrk$ is
generated by
the elements $ 1_\la$ and $ 1_\mu K_{\bar i}$ for $1\leq i \leq n$, $\la \notin \Lanr$ and $\mu \in \Lanr $ with $\mu_i=0$.
In particular, the quantum
queer Schur superalgebra $\Qrkq$
is generated by the  even generators
$X_{i,j}^{(m)}$,  $1_\la$
and the odd generators $\bar X_{i,j}$,
$K_{\bar i}$  $(1\leq i \neq j \leq n$,  $m \in \mbn$, $\la\in\Lanr)$
subject to the
relations (qa1)-(qa3), (qb1)-(qb3)  together with the following relations:
\begin{itemize}
\item[(qg1)]
$K_{\bar i}1_\mu=0 $  for $\mu\in \Lanr $ with $\mu_i=0$,
\\
$\sum\limits_{\nu\in\Lanr}1_\nu=1$,\quad $1_\la 1_\mu=\dt_{\la,\mu}1_\la$ for $\la,\mu\in\Lanr$, \\
$K_{\bar i}1_\la=1_\la K_{\bar i}$ for $\la\in\Lanr$ and $1\leq i\leq n$,
\\
$K_{\bar{i}}^2=\sum\limits_{\la\in\Lanr}(\bfv^{-1+\la_i}[\la_i]_\bfv- \bfv^{-1}(\bfv-\bfv^{-1})\sgpv{\la_i}{ 2})1_\la,$
\\
$K_{\bar i}K_{\bar j}=-K_{\bar j}K_{\bar i} \quad (i\neq j);$
\item[(qg2)]
$
X_{i,i+1}^{(m)} X_{j+1,j}^{(s)}=X_{j+1,j}^{(s)} X_{i,i+1}^{(m)}+\dt_{i,j}\sum\limits_{\la\in\Lanr\atop 1\leq t\leq \min (m,s)} X_{i+1,i}^{(s-t)}\sgpv{\la_i-\la_{i+1}+2t-m-s} {t} 1_\la X_{i,i+1}^{(m-t)};
$
\item[(qg3)]
$
\bar X_{i,i+1} \bar X_{j+1,j}+\bar X_{j+1,j} \bar X_{i,i+1}=\dt_{i,j}(\sum\limits_{\la\in\Lanr}(
\bfv^{\la_i}[{\la_{i+1}}]_\bfv+\bfv^{-\la_{i+1}}[{\la_{i}}]_\bfv)1_\la
+(\bfv-\bfv^{-1})K_{\bar i} K_{\ol{i+1}});
$
\item[(qg4)]

$ X_{i,i+1}^{(m)} 1_\la = \begin{cases}
    1_{\la+m\al_{i}}X_{i,i+1}^{(m)} &{\text{if $\la+m\al_{i}\in\La(n,r)$},} \\
0 &{\text{otherwise}},
\end{cases} $\\
$1_\la X_{i,i+1}^{(m)} =  \begin{cases}
X_{i,i+1}^{(m)}1_{\la-m\al_{i}} &{\text{if $\la-m\al_{i}\in\La(n,r)$},}\\
 0&{\text{otherwise}},
\end{cases}$\\
$X_{i+1,i}^{(m)}1_\la  =
\begin{cases}
1_{\la-m\al_i}  X_{i+1,i}^{(m)} &{\text{if $\la-m\al_{i}\in\La(n,r)$},}\\
 0&{\text{otherwise}},
\end{cases}$\\
$1_\la X_{i+1,i}^{(m)}  =
\begin{cases}
 X_{i+1,i}^{(m)}1_{\la+m\al_i}  &{\text{if $\la+m\al_{i}\in\La(n,r)$},}\\
 0&{\text{otherwise}};
\end{cases}$
\item[(qg5)]
$
\bar X_{i,i+1}1_\la =\begin{cases}1_{\la+\al_i} \bar X_{i,i+1},
 &{\text{if $\la+\al_{i}\in\La(n,r)$},}\\
  0&{\text{otherwise}},
\end{cases}$\\
$1_\la\bar X_{i,i+1} =\begin{cases} \bar X_{i,i+1}1_{\la-\al_i},
 &{\text{if $\la-\al_{i}\in\La(n,r)$},}\\
  0&{\text{otherwise}},
\end{cases}$
\\
$\bar X_{i+1,i}1_{\la}
=\begin{cases} 1_{\la-\al_i} \bar X_{i+1,i},
 &{\text{if $\la-\al_{i}\in\La(n,r)$},}\\
  0&{\text{otherwise}},
\end{cases}
$\\
$1_{\la}\bar X_{i+1,i}
=\begin{cases} \bar X_{i+1,i}1_{\la+\al_i} ,
 &{\text{if $\la+\al_{i}\in\La(n,r)$},}\\
  0&{\text{otherwise}};
\end{cases}
$\item[(qg6)]
$X_{i,i+1}^{(m)} \bar X_{j+1,j}=\bar X_{j+1,j} X_{i,i+1}^{(m)},\quad X_{i+1,i}^{(m)} \bar X_{j,j+1}=\bar X_{j,j+1} X_{i+1,i}^{(m)} \quad \text{if }  i\neq j,$
$$
\begin{aligned}
X_{i,i+1}^{(m)} \bar X_{i+1,i} =& \bar X_{i+1,i} X_{i,i+1}^{(m)}-\sum_{\la\in\Lanr}\bfv^{m-1-\la_i}K_{\ol{i+1}}1_\la X_{i,i+1}^{(m-1)}\\
& +\sum_{\la\in\Lanr}\bfv^{-m+1-\la_{i+1}}1_\la K_{\bar i}X_{i,i+1}^{(m-1)} -\sum_{\la\in\Lanr}\bfv^{-\la_{i+1}-\la_i}\bar X_{i,i+1} 1_\la X_{i,i+1}^{(m-2)},\\
\end{aligned}
$$
$$
\begin{aligned}
X_{i+1,i}^{(m)} \bar X_{i,i+1} =& \bar X_{i,i+1} X_{i+1,i}^{(m)}-\sum_{\la\in\Lanr}\bfv^{m-1}X_{i+1,i}^{(m-1)}K_{\bar i}
\bfv^{\la_{i+1}}1_\la\\
& +\sum_{\la\in\Lanr}\bfv^{-m+1+\la_i}X_{i+1,i}^{(m-1)} 1_\la K_{\ol{ i+1}} +\sum_{\la\in\Lanr}X_{i+1,i}^{(m-2)}\bfv^{\la_{i}+\la_{i+1}}1_\la\bar X_{i+1,i};
\end{aligned}
$$
\item[(qg7)]
$
X_{i,i+1}^{(m)} K_{\bar j} =K_{\bar j} X_{i,i+1}^{(m)}, \quad
X_{i+1,i}^{(m)} K_{\bar j} =K_{\bar j}X_{i+1,i}^{(m)} \quad \text{if } j\neq i,i+1,
$
\\
$
X_{i,i+1}^{(m)} K_{\bar i} =\bfv^{-m} K_{\bar i} X_{i,i+1}^{(m)}-\sum\limits_{\la\in\Lanr}\bfv^{-\la_i}1_\la\bar X_{i,i+1} X_{i,i+1}^{(m-1)},$\\
$K_{\ol {i+1}}X_{i+1,i}^{(m)} =\bfv^{-m}X_{i+1,i}^{(m)} K_{\ol {i+1}} + \sum\limits_{\la\in\Lanr}\bfv^{\la_{i+1}}X_{i+1,i}^{(m-1)}\bar X_{i+1,i}1_\la,
$
\\
$
X_{i,i+1}^{(m)} K_{\ol {i+1}} =\bfv^{m} K_{\ol {i+1}} X_{i,i+1}^{(m)}+\sum\limits_{\la\in\Lanr}\bfv^{-\la_{i+1}}1_\la\bar X_{i,i+1} X_{i,i+1}^{(m-1)},$\\
$K_{\bar i}X_{i+1,i}^{(m)} =\bfv^{m}X_{i+1,i}^{(m)} K_{\bar i} - \sum\limits_{\la\in\Lanr}\bfv^{\la_i}X_{i+1,i}^{(m-1)}\bar X_{i+1,i}1_\la;
$
\item[(qg8)]
$
\bar X_{i,i+1}K_{\bar j} =-K_{\bar j} \bar X_{i,i+1}, \quad
\bar X_{i+1,i} K_{\bar j} =-K_{\bar j}\bar X_{i+1,i} \quad \text{if } j\neq i,i+1,
$\\
$
K_{\bar i}\bar X_{i,i+1} + \bfv \bar X_{i,i+1}K_{\bar i}=\sum\limits_{\la\in\Lanr}\bfv^{-\la_i}X_{i,i+1}1_\la,$\\
$\bfv K_{\ol{i+1}}\bar X_{i,i+1} + \bar X_{i,i+1}K_{\ol{i+1}}=\sum\limits_{\la\in\Lanr}\bfv^{-\la_{i+1}}1_\la X_{i,i+1},$\\
$K_{\bar i}\bar X_{i+1,i} + \bfv \bar X_{i+1,i}K_{\bar i} = \sum\limits_{\la\in\Lanr}\bfv^{\la_i}X_{i+1,i}1_\la$,\\
$\bfv K_{\ol {i+1}}\bar X_{i+1,i} + \bar X_{i+1,i} K_{\ol {i+1}} = \sum\limits_{\la\in\Lanr}\bfv^{\la_{i+1}}1_\la X_{i+1,i}.
$
\end{itemize}
Here in (qg8) $X_{i,i+1}=X_{i,i+1}^{(1)}$, $X_{i+1,i}=X_{i+1,i}^{(1)}$.
\end{Thm}

\subsection{Quantum Frobenius morphism for queer Schur superalgebras}
Assume that $l>1$ is odd and $\Phi_l(\bfv)=0$ in $\mpK$,
where $\Phi_l$ is the $l$th cyclotomic polynomial.
By Proposition \ref{quantum Frobenius morphism} and Theorem \ref{ker of Phrk} we obtain the following result. Entirely similar results hold for the quantum Schur superalgebra.
\begin{Thm}\label{Frobenius morphism for quantum queer Schur algebras}
There is a natural $\mpK$-algebra homomorphism
$\ti\sfF_r:\Qlrkq\ra\Qrk$
such that
$$\ti\sfF_r(X_{i,j}^{(m)})=
\begin{cases}
x_{i,j}^{(m/l)}&\text{if $l|m$}\\
0&\text{otherwise,}
\end{cases}
\ti\sfF_r\big(\gp K \la\big)=
\begin{cases}
{\bpa h{l^{-1}\la}}&\text{if $l|\la_i$ $\forall i$}\\
0&\text{otherwise,}
\end{cases}
$$
and $\ti\sfF_r(\bar X_{i,j})=0$, $\ti\sfF_r(K_{\bar i})=0$ for $1\leq i \neq j \leq n$, $m \in \mbn$ and $\la\in\La(n,lr)$.
\end{Thm}

\section*{Data Availability}
All data generated or analyzed during this study are included in this published article (and its supplementary files).

\section*{Declaration}
The authors have no conflict of interest to declare that is relevant to this article.

\end{document}